\documentclass[reqno]{amsart}

\usepackage{etoolbox}
\usepackage[utf8]{inputenc}
\usepackage{amssymb, amsthm}
\usepackage{mathrsfs}
\usepackage{bm,bbm}
\usepackage{microtype} 
\usepackage{comment} 

\usepackage[left= 3.4 cm, right= 3.4 cm, top= 2.8 cm, bottom=2.7 cm, foot= 1.2 cm, marginparwidth=2.7 cm, marginparsep=0.5 cm]{geometry}

\usepackage{amsfonts}
\DeclareMathAlphabet{\mathpgoth}{OT1}{pgoth}{m}{n}
\DeclareMathAlphabet{\mathesstixfrak}{U}{esstixfrak}{m}{n}
\DeclareMathAlphabet{\mathboondoxfrak}{U}{BOONDOX-frak}{m}{n}
\usepackage{amsmath,amssymb}
\usepackage[bbgreekl]{mathbbol}
\usepackage{yfonts,mathtools}

\usepackage{tikz-cd}
\usepackage[all,cmtip]{xy}

\numberwithin{equation}{section}
\usepackage{soul}

\usepackage{hyperref}
\hypersetup{colorlinks}
\definecolor{darkred}{rgb}{0.5,0,0}
\definecolor{darkgreen}{rgb}{0,0.5,0}
\definecolor{darkblue}{rgb}{0,0,0.5}
\hypersetup{colorlinks, linkcolor=darkblue, filecolor=darkgreen, urlcolor=darkred, citecolor=darkblue}
\makeatletter 
\@addtoreset{equation}{section}
\makeatother  

\numberwithin{equation}{section}

\newtheorem{thm}{Theorem}[section]
\newtheorem{cor}[thm]{Corollary}

\newtheorem{conj}[thm]{Conjecture}
\newtheorem{prop}[thm]{Proposition}

\newtheorem{lemma}[thm]{Lemma}
\theoremstyle{definition}
\newtheorem{defn}[thm]{Definition}
\theoremstyle{remark}
\newtheorem{rem}[thm]{Remark}

\usepackage{xcolor}

\newcommand{\beq}{\begin{equation}}
\newcommand{\eeq}{\end{equation}}
\newcommand{\beqn}{\begin{equation*}}
\newcommand{\eeqn}{\end{equation*}}
\newcommand{\ov}{\overline}
\newcommand{\mb}{\mathbb}
\newcommand{\mc}{\mathcal}

\newcommand{\C}{\mathbb{C}}

\newcommand{\wh}{\widehat}

\title{Exotic affine varieties and SYZ mirror symmetry}

\author{Denis Auroux}
\address{Harvard University, 1 Oxford St, Cambridge, MA 02138, USA}
\email{auroux@math.harvard.edu}

\author{Shaoyun Bai}
\address{MIT, 77 Massachusetts Avenue Cambridge, MA 02139, USA}
\email{shaoyunb@mit.edu}

\author{Daniel Pomerleano}
\address{University of Massachusetts, Boston, 100 William T, Morrissey Blvd, Boston, MA 02125, USA}
\email{Daniel.Pomerleano@umb.edu}

\begin{document}
  
\begin{abstract}
We show that the suspension of the tom Dieck--Petrie surface is an exotic $\mathbb{C}^4$, answering a question of Kaliman and Zaidenberg. The method of proof is inspired by SYZ mirror symmetry.
\end{abstract}

\maketitle

\setcounter{tocdepth}{1}
\tableofcontents
\section{Introduction}
\subsection{Main results}

An \emph{exotic affine space} is a smooth complex affine variety $X=\operatorname{Spec}(A)$ which is diffeomorphic to affine space but is not algebraically isomorphic to it. There are many known constructions of exotic affine spaces.  Our starting point is the classical tom Dieck--Petrie surface \cite{tomDieckPetrie} $$H=\{g=0\}\subset \C^3,$$ where
$$g(x,y,z)=x^3z^2+3x^2z-y^2z+3x-2y-1.$$
The surface $H$ is a smooth contractible affine surface of logarithmic
Kodaira dimension $\bar\kappa(H)=1.$ In particular, it is not isomorphic to $\C^2$, whose logarithmic Kodaira dimension is $-\infty$. Consider
the suspension of the tom Dieck--Petrie surface,
\[
M = \bigl\{(u,v,x,y,z)\in\C^5 \mid uv=g(x,y,z)\bigr\}.
\]
The variety $M$ is smooth, contractible, and diffeomorphic to
$\mathbb{R}^8$ by \cite[Corollary~4.1]{KalimanZaidenberg}. The log Kodaira dimension and Makar-Limanov invariant (\cite{MakarLimanovRussellCubic}) of $M$ also agree with those of affine space by \cite[Theorem~5.1 and Remark~5.2]{KalimanZaidenberg}. In \cite[Remark 6.2 and Question A]{KalimanZaidenberg}, Kaliman and Zaidenberg ask whether this is an exotic $\mathbb{C}^4$ (see also \cite{KalimanKutzschebauch}). Our main result is: 

\begin{thm}\label{thm:main}
The Stein manifold underlying $M$ is not biholomorphic to $\C^4$.
\end{thm}

\begin{rem}\label{cor:zaidenberg}
The question of whether $M$ is exotic has been historically connected to several other questions in affine algebraic and Stein geometry. Kaliman and Zaidenberg show in \cite[Theorem 5.1]{KalimanZaidenberg} that the algebraic automorphism group of $M$ acts transitively. As a consequence, $M$ gives a negative example towards both the algebraic and analytic versions of Problem~2.8 in \cite{MontrealProblems}. By the main result of \cite{KalimanKutzschebauch}, $M$ also provides a counterexample to Conjecture 1.4 of \cite{TothVarolin}, i.e., even though $M$ is diffeomorphic to $\mathbb{C}^4$ and satisfies the holomorphic density property, $M$ is not biholomorphic to $\mathbb{C}^4$.  
\end{rem}

\begin{rem}\label{rem:subsequent-work}
Theorem~\ref{thm:main} and its implication for the T\'oth--Varolin conjecture were announced by the third author at the CMSA Workshop on Lagrangian Floer Theory and Applications on September~28, 2026. In the first version of \cite{Hua26}, Huang
combined this announced result with a stabilization argument to obtain a counterexample to holomorphic cancellation. Subsequently, Gorai~\cite{Gor26} obtained different counterexamples to the T\'oth--Varolin conjecture using McLean's computations of symplectic cohomology of Kaliman modifications with point centers ~\cite{McL09}. In a revised version of \cite{Hua26}, Huang likewise used the
McLean examples to give an alternative example where  holomorphic cancellation does not occur. 
\end{rem}

\subsection{Method of proof}
Theorem~\ref{thm:main} follows from a stronger statement in symplectic
geometry.  

We consider a degeneration of the defining polynomials. For
$t\geq 0$, set
$$ g_t(x,y,z) =t^5g(x/t,y/t^2,z/t) =x^3z^2-y^2z+3t^2x^2z+3t^4x-2t^3y-t^5
$$
and
$$ M_t =\{(u,v,x,y,z)\in\C^5\mid uv=g_t(x,y,z)\}. $$
The projection $M_t\to\C^3_{x,y,z}$ is a conic bundle whose fibers
degenerate over $g_t^{-1}(0)$.  For every $t>0$, the map
\[
 (u,v,x,y,z) \longmapsto (t^2u,t^3v,tx,t^2y,tz)
\]
is a biholomorphism from $M=M_1$ to $M_t$.  It is therefore enough to
prove the result for one sufficiently small positive value of $t$. We prove the following result: 
\begin{thm} \label{thm:nondisplaceable} For $t$ sufficiently small and an appropriate exhaustive Stein potential $F_t$, there is an immersed Lagrangian submanifold   \begin{align} S^2 \times T^2 = L_t \looparrowright (M_t,\sqrt{-1}\,\partial\bar\partial F_t) \end{align} which is Hamiltonian non-displaceable.   \end{thm}

Let us first give the short argument for why this implies Theorem \ref{thm:main}: \vskip 5 pt 

\emph{Proof of Theorem \ref{thm:main} from Theorem \ref{thm:nondisplaceable}:}  Suppose, for contradiction, that there is a biholomorphism $\Phi\colon M_t\to\C^4$. Then the transferred Stein potential $\widetilde F_t:=F_t\circ\Phi^{-1}$ is an exhausting strictly
plurisubharmonic function on $\C^4$.  Applying the theorem of Eliashberg--Gromov \cite[Proposition 1.4.A]{EliashbergGromov} (see also \cite[Propositions 11.8, 11.22]{CieliebakEliashberg}) to $\widetilde F_t$ and the
standard quadratic exhaustion $\rho(z)=\frac12|z|^2$ gives a
symplectomorphism
\[
\Psi\colon
\bigl(\C^4,\sqrt{-1}\,\partial\bar\partial\widetilde{F}_t \bigr)
\longrightarrow
\bigl(\C^4,\omega^{\mathrm{std}}\bigr).
\]
Consequently, $\Psi\circ\Phi$ is a symplectomorphism from
$(M_t,\omega_t)$ to standard symplectic affine space.  The image of the
compact immersed Lagrangian $L_t$ is Hamiltonian displaceable (by a compactly supported Hamiltonian isotopy). Pulling this compactly supported Hamiltonian isotopy back by
$\Psi\circ\Phi$ would displace $L_t$.  Thus $M_t$, and hence $M$, is not
biholomorphic to $\C^4$. \qed. \vskip 5 pt 

The Lagrangian is constructed in the central fiber $M_0$ defined by the equation:
 $$ M_0=\{uv=x^3z^2-y^2z\}.$$ 
Although $M_0$ is singular, the Lagrangian $L_0$ lies in its smooth locus and projects to the product torus  \begin{align} \{|x|=|y|=|z|=1\} \subset \mathbb{C}^3_{x,y,z}. \end{align}
We refer the reader to \S \ref{s:construction} for further details and how it is deformed to the Lagrangian $L_t$. 

The principal antecedent of our argument is the work of Seidel and Smith \cite{SeidelSmith}. Seidel and Smith begin with Ramanujam's surface $\mathfrak{R}$, which is a smooth contractible affine surface of logarithmic Kodaira
dimension $2$. Its powers $\mathfrak{R}^m, m>1$ are again diffeomorphic to $\mathbb{C}^{2m}$ and have log Kodaira dimension $2m$, giving examples of exotic affine spaces. They showed that
the exoticness of $\mathfrak{R}^m$ can be detected symplectically
by constructing a compact Floer-theoretically essential Lagrangian torus in $\mathfrak{R}^m$. Our argument follows the same general strategy. However, as noted above, the exoticness of the examples considered here appears to be invisible to the methods presently available in affine algebraic geometry. 

\subsection{Motivation from SYZ mirror symmetry} \label{section:SYZmirror}
The construction of our Lagrangian $L_t$ is guided by the SYZ fibrations on conic bundles considered in \cite{AbouzaidAurouxKatzarkov}. The SYZ mirror prescription in \cite{AbouzaidAurouxKatzarkov} (and its extension to non-maximal degenerations, cf.\ \S 10.1 of \emph{loc.cit.}) produces a Landau--Ginzburg model from the enumerative geometry of a Lagrangian torus fibration on the affine conic bundle $M_t$ (near the tropical limit $t\to 0$). This fibration is constructed from $S^1$-invariant lifts of product tori in the reduced space (identified with $\C^3$ with coordinates $x,y,z$ via a suitable Moser symplectomorphism). The coordinate charts of the mirror corresponding to the various types of smooth fibers (lifts of reduced tori which are disjoint from the discriminant locus $\{g_t(x,y,z)=0\}$ and link it in different manners) assemble to give an open dense subset in a toric variety $\mathcal{Y}$ whose moment polytope $\Delta$ is given by
$$\Delta=\{(\xi_x,\xi_y,\xi_z,\eta)\in\mathbb{R}^4\,|\,\eta \geq \max(3\xi_x+2\xi_z,\,2\xi_y+\xi_z,
\,2\xi_x+\xi_z-2,\,\xi_x-4,\,\xi_y-3,\,-5)\},$$
and the superpotential enumerating Maslov index 2 holomorphic discs bounded by these tori is given by an explicit polynomial on $\mathcal{Y}$. 
In this case, the five facets of $\Delta$ all meet at a single vertex $(-1,-2,-1,-5)$, and $\mathcal{Y}$ can be identified with a  quotient of $\C^5$ by $\C^*$, which is smooth outside of certain strata of codimension 2 or higher. The origin lies on
a smooth codimension 2 stratum, whose open star in $\Delta$ determines an affine chart of $\mathcal{Y}$ modeled on $(\C^*)^2\times \C^2$ with coordinates $(S,T,U,V)$, in terms of which the superpotential can be expressed as $W=TU^3+T^{-1}V^2+U^2V$. The key observation motivating the present work is that $W$ has critical points along the codimension 2 stratum $U=V=0$. If these points corresponded to honest Lagrangian tori, this would suffice to conclude by a standard argument that these tori are Floer-theoretically essential, and hence the Fukaya category of $M_t$ is non-trivial.

However, the codimension 2 strata of $\mathcal{Y}$ do not correspond to objects supported on smooth torus fibers. Tracing through the arguments in \cite{AbouzaidAurouxKatzarkov}, the
region of $\mathcal{Y}$ of interest to us corresponds to
Lagrangian tori whose projection to the reduced space is close to the unit size product torus to which $L_0$ projects. Near the unit product torus, the two adjacent tropical chambers are distinguished by whether $|x^3z^2/y^2 z|$ is less or greater than one. The chamber in which $y^2z$ dominates gives the chart $U \ne0$, and the chamber in which $x^3z^2$ dominates gives the chart $V\ne0$. The stratum $U=V=0$ is missing from both charts, and to the best of our knowledge its points can only be realized by singular Lagrangians. A slight modification of the construction in \emph{loc.cit.} would exhibit our immersed Lagrangian $L_t \looparrowright M_t$ as a singular fiber which lies in between those two charts -- in the sense that the two possible ways of smoothing the self-intersection locus of $L_t$ by Lagrangian surgery produce Lagrangian tori on opposite sides of the wall.

The idea that neighborhoods of the ``missing'' codimension 2 loci in SYZ mirror spaces can be recovered from such immersed Lagrangians was described by Fukaya in a 2009 talk. It is natural to expect that the presence of a critical point of the superpotential along such a stratum of the mirror should imply the Floer non-triviality of the corresponding immersed Lagrangian, and indeed \cite[Corollary 6.8]{HKL23} establishes an instance of this principle for a certain immersed Lagrangian in the Grassmannian $\mathrm{Gr}(2,\C^4)$. The argument we give below is an elaboration on similar ideas, adapted to the specific geometric features of our immersed Lagrangians.

We expect that this perspective may be useful for distinguishing other exotic Stein manifolds beyond the specific case considered here. A next case which is likely amenable to this line of thought would be the Koras--Russell threefold of the second kind (see \cite{KR97,KML97}):
$$ H'=\{x+y(x^2+z^3)+t^2=0\}\subset\mathbb C^4.$$
along with its suspension
\[
M'=\{(u,v,x,y,z,t)\in\mathbb C^6\mid uv=g_2(x,y,z,t)\},
\]
where $g_2(x,y,z,t)$ is the defining equation for the threefold. The SYZ mirror prescription of \cite{AbouzaidAurouxKatzarkov} yields the toric variety $\mathcal{Y}'=\mathbb A^4\times\mathbb C^*$, equipped with certain superpotentials $W_{M'}$, $W_{H'}$ for the conic bundle and the hypersurface respectively. Both superpotentials have the same Morse--Bott critical locus isomorphic to $\mathbb{A}^1\times\mathbb C^* \subset \mathcal{Y}'.$

\begin{conj}
Both $H'$ and $M'$, equipped with suitable exhaustive Stein
potentials, admit compact Floer-theoretically essential immersed
Lagrangian submanifolds. In particular, $H'$ is not biholomorphic
to $\mathbb C^3$ and $M'$ is not biholomorphic to $\mathbb C^5$.
\end{conj}

The new feature of these examples is that the critical locus
of the superpotential has codimension three. The general philosophy of SYZ mirror symmetry predicts that realizing these critical points on the symplectic side
will require more singular Lagrangian immersions than the one
considered in this paper (related to Sheridan's construction of immersed Lagrangian spheres in higher-dimensional pairs of pants \cite{She11}).

\subsection{Organization}
We provide a more detailed description of the construction of the immersed Lagrangian $S^2 \times T^2$ in Section \ref{s:construction}. In Section \ref{section:Floer-compute}, we show that this Lagrangian is Hamiltonian non-displaceable by computing its self-Floer cohomology equipped with the trivial bounding cochain. This paper has two appendices. In Appendix \ref{append:A}, we provide details on constructing K\"ahler forms on $M_t$ that allow us to directly transport the Lagrangian $L_0 \looparrowright M_0$ into $L_t \looparrowright M_t$. In Appendix \ref{s:fukaya-immersed}, following \cite{fukaya-immersed}, we discuss some background on the immersed Lagrangian Floer theory used in this paper.

\subsection*{Acknowledgment} S.B. was supported by the NSF standard grant DMS-2404843 and CAREER grant DMS-2540393. D.P. was supported by NSF DMS-2604648.

\subsection*{Declaration of AI use} This project began when the third author asked ChatGPT 5.5 Pro to compute the critical locus of the superpotential for the mirror superpotential described in \S \ref{section:SYZmirror}. This provided initial impetus to the project, but that model was unable to proceed meaningfully with the arguments needed to turn the heuristic into a proof. The authors then developed the proof presented here with the following exceptions. We used ChatGPT 5.6 Pro to draft a proof of Proposition \ref{prop:ambient-kahler-potential}, hoping to provide a detailed account of the folklore statement that one can interpolate between the K\"ahler forms obtained from two plurisubharmonic functions over a complex manifold in our context. We then simplified and streamlined the proof, which is presented in Appendix \ref{append:A}. ChatGPT 6 Astra was also used to streamline the authors' proof of Lemma \ref{lem:signs}, which initially relied on a different symmetry between the two moduli spaces. 

\section{Constructing the monotone Lagrangian} \label{s:construction}
In this section, we construct a monotone immersed Lagrangian submanifold $S^2 \times T^2$ in the suspension of the tom Dieck--Petrie surface $M$ using its description as a conic bundle.

Set \[ Q := \left\{ (\widetilde{u},\widetilde{v},w)\in\mathbb{C}^3 \ \middle|\ \widetilde{u}\widetilde{v}=w-1 \right\} \] and \[ \mathcal{U}_0 := \mathbb{C}_{x,y}^2\times Q. \]
Recall that $M_0=\{uv=x^3z^2-y^2z\}$.
\begin{lemma}\label{lemma:biholomorphism} There is a biholomorphism \[ M_0\cap\{xyz\neq 0\} \cong \mathcal{U}_0\cap\{xyw\neq 0\}. \] \end{lemma} \begin{proof} On the locus \(xyz\neq 0\), the defining equation of \(M_0\) can be rewritten as \[ \frac{u}{y^2z}\,v = \frac{x^3z}{y^2}-1. \] We therefore define \[ \widetilde{u}:=\frac{u}{y^2z}, \qquad \widetilde{v}:=v, \qquad w:=\frac{x^3z}{y^2}. \] These coordinates satisfy $\widetilde{u}\widetilde{v}=w-1$.  \end{proof} We equip $\mathcal{U}_0$ with the restriction of the product K\"ahler form on \(\mathbb{C}^5\) given by \[ \begin{split} \omega^{\mathrm{prod}} ={}& \frac{\sqrt{-1}}{2}\,dx\wedge d\overline{x} + \frac{\sqrt{-1}}{2}\,dy\wedge d\overline{y} + \frac{\sqrt{-1}}{2}\,dw\wedge d\overline{w} \\ &+ \frac{\sqrt{-1}\kappa}{2}\, d\widetilde{u}\wedge d\overline{\widetilde{u}} + \frac{\sqrt{-1}\kappa}{2}\, d\widetilde{v}\wedge d\overline{\widetilde{v}}, \end{split} \] where \(\kappa>0\) will be fixed later. A K\"ahler potential is \begin{equation}\label{eqn:product-potential} F^{\mathrm{prod}} = \frac{1}{2} \left( |x|^2+|y|^2+|w|^2 \right) + \frac{\kappa}{2} \left( |\widetilde{u}|^2+|\widetilde{v}|^2 \right). \end{equation}
We take
\[
\gamma=S^1=\{w\in\mathbb{C}\mid |w|=1\}.
\]
Inside \(Q\), consider 
\begin{equation}\label{eqn:lag-s-2}
L_\gamma := \left\{ (\widetilde{u},\widetilde{v},w)\in Q \ \middle|\ w\in\gamma,\ |\widetilde{u}|=|\widetilde{v}| \right\}.
\end{equation}
Away from \(w=1\), this is a circle bundle over \(\gamma\setminus\{1\}\). The circle collapses at each of the two ends approaching \(w=1\), so its normalization is naturally a sphere. We denote the resulting map by \begin{align} \label{eq:igamma} \iota_\gamma \colon S^2\looparrowright Q. \end{align} 
The two poles in $S^2$ are mapped to the same point $q_0:=(0,0,1)\in Q$ and \(\iota_\gamma\) is injective away from these two points.

\begin{lemma} The map \eqref{eq:igamma} is a smooth Lagrangian immersion.  \end{lemma}
\begin{proof} The Lagrangian condition can be explicitly verified away from the singular point, by a standard argument: $L_\gamma$ is invariant under the Hamiltonian $S^1$-action which rotates $\widetilde{u}$ and $\widetilde{v}$ in opposite directions, and it is the lift to the zero level of the moment map of the (trivially Lagrangian) submanifold $\gamma$ of the reduced space (identified with $\C$ by projection to the $w$ variable). 
We now check smoothness near \(q_0\). For
\(\zeta\in\mathbb{C}\) with \(|\zeta|\) sufficiently small, define
\[
\begin{aligned}
w_\pm(\zeta)
&=
1-\frac{|\zeta|^4}{2}
\mathbin{\pm}
\sqrt{-1}\,|\zeta|^2
\sqrt{1-\frac{|\zeta|^4}{4}},
\\
\widetilde v_\pm(\zeta)
&=
\overline\zeta
\left(
-\frac{|\zeta|^2}{2}
\mathbin{\pm}
\sqrt{-1}\sqrt{1-\frac{|\zeta|^4}{4}}
\right).
\end{aligned}
\]
The two local branches are
\[
\iota_\pm(\zeta)
=
\bigl(
\zeta,\widetilde v_\pm(\zeta),w_\pm(\zeta)
\bigr).
\]
We have
\[
\zeta\widetilde v_\pm(\zeta)
=
w_\pm(\zeta)-1,
\]
so \(\iota_\pm(\zeta)\in Q\). Moreover,
\[
\begin{aligned}
|\widetilde v_\pm(\zeta)|^2
&=
|\zeta|^2
\left(
\frac{|\zeta|^4}{4}
+
1-\frac{|\zeta|^4}{4}
\right)= |\zeta|^2,
\end{aligned}
\]
and
\[
\begin{aligned}
|w_\pm(\zeta)|^2
&=
\left(
1-\frac{|\zeta|^4}{2}
\right)^2
+
|\zeta|^4
\left(
1-\frac{|\zeta|^4}{4}
\right)=1
\end{aligned}
\]
Thus the images of \(\iota_\pm\) lie in \(L_\gamma\). The maps \(\iota_\pm\) are smooth at \(\zeta=0\), and their tangent
spaces there are
\begin{align} \label{eq:limitingtangentplanes}
\Lambda_+
=
\left\{
(a,\sqrt{-1}\,\overline a,0)
\mid a\in\mathbb{C}
\right\}, \quad \Lambda_-
=
\left\{
(a,-\sqrt{-1}\,\overline a,0)
\mid a\in\mathbb{C}
\right\}
\end{align}
Since these planes meet transversely at the origin, the two branches are immersed and meet transversely at \(q_0\).
\end{proof} 

 We now construct a Lagrangian immersion \[ \iota_0\colon T^2 \times S^2 \looparrowright \mathcal{U}_0 \] whose image has a clean self-intersection along a copy of \(T^2\). Consider the product torus \[ T := \left\{ (x,y)\in\mathbb{C}^2 \ \middle|\ |x|=|y|=1 \right\}. \] This is a Lagrangian torus in the first \(\mathbb{C}^2\)-factor.  We define \[ \iota_0 := \iota_{T} \times\iota_\gamma \colon T^2\times S^2 \longrightarrow \mathbb{C}^2\times Q=\mathcal{U}_0. \] Its image will be denoted by \[ L_0'\looparrowright (\mathcal{U}_0,\omega^{\mathrm{prod}}). \] Since \(\gamma\) avoids \(w=0\), the image of \(L_0'\) is contained in \(\mathcal{U}_0\cap\{xyw\neq0\}\), and therefore corresponds under Lemma~\ref{lemma:biholomorphism} to a Lagrangian immersion in \(M_0\cap\{xyz\neq0\}\). 
 \begin{cor} \label{cor:product-immersion} The map \[ \iota_0\colon T^2\times S^2\longrightarrow \mathcal{U}_0 \] is a smooth Lagrangian immersion. Its self-intersection is clean, and its double locus in \(\mathcal{U}_0\) is the torus \[ T := \left\{ (x,y,0,0,1)\in \mathcal{U}_0 \ \middle|\ |x|=|y|=1 \right\}. \] \end{cor} 

Let
\[
\Phi\colon \mathcal{U}_0\cap\{xyw\neq 0\}
\longrightarrow M_0\cap\{xyz\neq 0\}
\]
be the biholomorphism from Lemma~\ref{lemma:biholomorphism}.  We denote by
\[
L_0:=\Phi(L_0')\looparrowright M_0\cap\{xyz\neq 0\}
\]
the resulting immersed submanifold. Note that the points of $L_0$ satisfy
\begin{align} \label{eq:LOprojectstandard}
|x|=|y|=|z|=1.
\end{align}
Note that the singular locus of $M_0$ is the union of the two
coordinate lines
$$\operatorname{Sing}(M_0)=\{u=v=y=0,\;xz=0\},$$
and hence is disjoint from $L_0$. 

Of course, the immersion $L_0$ is not Lagrangian with respect to the standard symplectic form on the smooth locus, $M_0^{\operatorname{sm}}.$ However, the next proposition extends the
product K\"ahler form near $L_0$ to an ambient K\"ahler form which is standard, up to scale, at infinity. 

Set
\[
\Omega:=({\mb C}^*)^3_{x,y,z}\times {\mb C}^2_{u,v}.
\]
On $\Omega$, the product potential from
\eqref{eqn:product-potential}, written in the original coordinates, is
\begin{equation}\label{eqn:transported-product-potential}
\phi
=
\frac12\left(
|x|^2+|y|^2+\frac{|x|^6|z|^2}{|y|^4}
\right)
+
\frac{\kappa}{2}\left(
\frac{|u|^2}{|y|^4|z|^2}+|v|^2
\right).
\end{equation}
We also set
\begin{equation}\label{eqn:standard-potential}
F^{\rm std}
=
\frac12\left(|x|^2+|y|^2+|z|^2\right)
+
\frac{\kappa}{2}\left(|u|^2+|v|^2\right).
\end{equation}

\begin{prop}
\label{prop:ambient-kahler-potential}
For all sufficiently large $E>0$, there exists a smooth strictly plurisubharmonic function
\[
F_E\colon {\mb C}^5\longrightarrow{\mb R}
\]
with the following properties:
\begin{enumerate}
\item on a neighborhood of \(L_0\), $F_E$ differs from $\phi$ by a linear function of $\log|x|$, $\log|y|$, $\log|z|$;
\item
outside a compact subset of \({\mb C}^5\), 
\[
F_E=A_EF^{\rm std}-C_E
\]
for some constants $A_E, C_E>0$;
\item With respect to the K\"ahler form $\omega_0$ on the smooth locus of $M_0$ defined by restriction of 
\[
\omega_{\mathbb{C}^5}=dd^cF_E,
\]
\(L_0\looparrowright M_0^{\rm sm}\) is a clean immersed
monotone Lagrangian, i.e., for every admissible class
\(\beta\),
\begin{equation}\label{eqn:L0-monotone}
\int_\beta\omega_0=\frac E2\,\mu(\beta).
\end{equation}
\end{enumerate}
\end{prop}
\begin{proof} See Proposition \ref{prop:ambient-kahler-potential-detailed}. \end{proof}

The logarithmic terms in item (1) of the Proposition are pluriharmonic, so the K\"ahler form near $L_0$ agrees with the product K\"ahler form $dd^c\phi$. Their purpose is to adjust the periods of the Liouville form $d^cF_E$ along $L_0$ so as to achieve monotonicity.
\smallskip

We now equip $M_t$ with the K\"ahler form $\omega_t=\omega_{\C^5}|_{M_t}$. A standard Moser type argument gives: 

\begin{lemma}\label{lemma:moser}
For \(t>0\) sufficiently small, any open subset
\(U\subset M_0^{\mathrm{sm}}\) with compact closure, equipped with
\(\omega_0|_U\), is exact symplectomorphic to an open subset
\(U_t\subset M_t\) with compact closure, equipped with
\(\omega_t|_{U_t}\). Moreover, the symplectomorphism is induced by an
ambient Hamiltonian isotopy of \(\mathbb C^5\), and this isotopy can be
made arbitrarily \(C^\infty\)-close to the identity by taking \(t\)
sufficiently small.
\end{lemma}

Therefore, using the Lagrangian immersion $L_0 \looparrowright (M_0 \cap \{yz \neq 0\}, \omega_0)$, by composing with the symplectomorphism constructed in Lemma \ref{lemma:moser}, we obtain a monotone Lagrangian immersion
\begin{equation}
    S^2 \times T^2 = L_t \looparrowright (M_t, \omega_t)
\end{equation}
which intersects itself cleanly along a copy of $T^2$.

\section{Classification of Maslov index 2 discs}\label{section:Floer-compute}

\subsection{Setup: immersed Floer theory, grading, and Maslov index} \label{section:Maslovindices}
Our approach to prove Theorem \ref{thm:nondisplaceable} is to show that the immersed Lagrangian $L_t\looparrowright M_t$ is Floer-theoretically strongly unobstructed and has non-vanishing Floer cohomology. This in turn relies on a study of the simplest (Maslov index 2) families of holomorphic discs bounded by $L_0\looparrowright M_0$, proving that these are regular and that their contributions to the Floer-theoretic obstruction $\mathfrak{m}_0$ and to the Floer differential $d=\mathfrak{m}_1$ (or at least to the portion which maps to the degree $0$ generators) cancel out.

For convenience, we use the de Rham model for immersed Lagrangian Floer theory described in \cite[Section 3]{fukaya-immersed} and summarized in Appendix \ref{s:fukaya-immersed}. In our setting, all relevant families of holomorphic discs will be regular, so that the machinery of Kuranishi structures is not necessary; we note that, when classical transversality holds, the Kuranishi count agrees with the naive count (see Proposition \ref{prop:kuranishi=classical}).

\begin{rem}
    Our argument could equally well be formulated in terms of a Morse model for immersed Floer theory based on treed holomorphic discs, as in \cite{charest-woodward}. The equivalence between the two models in our setting follows from the observation that, because we are only counting configurations of total Maslov index $2$, the treed discs that come up in our argument consist of a single disc component, whose boundary marked points are constrained to lie on the ascending or descending manifolds of Morse critical points. The de Rham or Morse cochains we consider correspond to the fundamental cycles of $L_t$ itself and its self-intersection locus, and the dictionary between the two types of boundary insertions is straightforward.
\end{rem}

In the de Rham model, the Floer complex $CF^*(L_t)$ is defined as the space of differential forms on the fiber product $L_t\times_{M_t} L_t$, which in our case consists of three
disjoint components: the diagonal, which we identify with $L_t$ itself, and two switching components $L_{t,\pm}$ (diffeomorphic to $T^2$) corresponding to the double locus of the immersion (cf.\ Corollary \ref{cor:product-immersion}). 

In this section, we review the setup of Appendix \ref{s:fukaya-immersed} and discuss gradings and Maslov index, with the goal of establishing the following:

\begin{prop}\label{prop:maslovgrading}
    The Floer complex $CF^*(L_t)$ admits a natural grading for which
    \begin{equation}\label{eq:floercomplex}
    CF^i(L_t;\mathbb{R})=\Omega^i(L_t)\oplus \Omega^{i-1}(L_{t,+})\oplus \Omega^{i-1}(L_{t,-}) \quad \text{and}\quad CF(L_t;\Lambda_0)=
CF(L_t;\mathbb{R})\widehat{\otimes}_{\mathbb{R}} \Lambda_0.
\end{equation}
With respect to this grading, the part of the multilinear map $\mathfrak{m}_k:CF(L_t;\Lambda_0)^{\otimes k}\to CF(L_t;\Lambda_0)$ which counts holomorphic discs in the relative homology class $\beta\in H_2(M_t,L_t;\mathbb{Z})$ has degree 
\begin{equation}\label{eq:degmk}
\deg(\mathfrak{m}_k^\beta)=2-k-\mu(\beta),
    \end{equation}
where the Maslov index $\mu(\beta)\in 2\mathbb{Z}$ is equal to the Maslov index of $\pi_*(\beta)\in H_2(\C^3,\pi(L_t);\mathbb{Z})$, the image of $\beta$ under the projection $\pi:M_t\to \C^3$, and also equal to twice the intersection number with the divisor $D_0=\{xyz=0\}$:
\begin{equation}\label{eq:maslovindex}
\mu(\beta)=\mu(\pi_*(\beta))=2\,\beta\cdot [D_0]
\end{equation}
\end{prop}

\begin{proof}
 We consider the meromorphic volume form $\Omega_t$ on $M_t$ with simple poles along $D_0$ obtained by taking the residue of the meromorphic volume form 
\[\frac{1}{uv-g_t}\cdot\frac{dx}{x}\wedge \frac{dy}{y}\wedge \frac{dz}{z}\wedge du\wedge dv\] on $\C^5$. This form can be expressed on the charts $u\neq 0$ and $v\neq 0$ as
\[\Omega_t=\frac{dx}{x}\wedge \frac{dy}{y}\wedge \frac{dz}{z}\wedge \frac{du}{u}=-\frac{dx}{x}\wedge \frac{dy}{y}\wedge \frac{dz}{z}\wedge \frac{dv}{v},\]
however we note that it extends smoothly across $u=v=0$.

The volume form $\Omega_t$ determines a trivialization of $\det(TM_t)$ outside of $\{xyz=0\}$, with respect to which the immersed Lagrangian submanifold $L_t$ admits a graded lift (i.e., a lift of its tangent bundle to the fiberwise universal cover of the Lagrangian Grassmannian). In fact, $L_0$ is special Lagrangian with respect to $\Omega_0$ using the condition \eqref{eq:LOprojectstandard}. This determines for each point $x\in L_{t,\pm}$ a preferred homotopy class of path $\lambda_x:[0,1]\to \mathcal{L}\mathrm{Gr}_x$ connecting the tangent spaces to the two branches of $L_t$ at $x$. The index of the Fredholm operator $\overline{\partial}_{Z_-,\lambda_x}$ associated to this path is equal to $1$. (This is most easily seen for $L_0$: it is a basic fact about special Lagrangian planes in $\C^2$ that the constant phase condition with respect to $\Omega_0$ forces the index of the $\bar\partial$ operator along the normal direction to the self-intersection locus to be $1$.) Thus, for this choice of grading data the grading of differential forms on the switching components is shifted by $1$. 

Moreover, we claim that the bundle $\Theta_-$ appearing in Definition \ref{defn:floer-cochain} is trivial. We prove this for $t=0$, the general case follows by homotopy invariance. Consider the Lagrangian torus $L_{sm}$ obtained from $L_0$ by Lagrangian surgery along the self-intersection locus in either direction (this amounts to deforming the path $\gamma$ in the $w$-plane slightly to avoid $w=1$), and observe that we can take each path $\lambda_x$ to be the family of tangent planes to $L_{sm}$ along an arc that runs across the surgery neck at $x$. The easiest way to pick a family of such arcs continuously over all of $L_{0,\pm}$ is to choose one at some base point and then transport it by a $T^2$-action on $M_0$ that rotates $x,y,z$ (and hence also $u,v$) while preserving $w$. (The actual family of paths $\lambda_x$ depends nontrivially on the chosen weights of the actions on $u$ and $v$, but this does not affect the outcome.) The key observation is now that any chosen spin structure on $L_0$ deforms to a spin structure on $L_{sm}$. This spin structure determines trivializations of the Lagrangian planes in the paths $\lambda_x$, $x\in L_{0,\pm}$, consistently with the trivializations of the end points $T_{\iota_\pm(x)}L_0$ determined by the spin structure of $L_0$. This consistency of spin trivializations across the whole family of paths over $L_{0,\pm}$ implies that the index bundle $\Theta_-$ is trivial. (Note that the index lines correspond in our case to the kernels of the operators $\overline{\partial}_{Z_-,\lambda_x}$, which are mapped to each other under the same $T^2$-action that generates the family of paths $\lambda_x$.) It follows that the Floer complex $CF(L_t)$ is given by \eqref{eq:floercomplex} as claimed.

Next, we consider the moduli space $\mathcal{M}_{k+1}(L_t;\vec{a};\beta)$ of holomorphic discs with $k+1$ boundary marked points representing the class $\beta\in H_2(M_t,L_t;\mathbb{Z})$. The index of the linearized Cauchy-Riemann operator $D_{\overline\partial}$ at a point of this moduli space can be determined by first considering a related Cauchy-Riemann operator $D'$ where the domain is completed to a disc and the boundary condition is extended over each boundary marked point by gluing in the path $\lambda_x:[0,1]\to \mathcal{L}\mathop{Gr}_x$. This increases the index of the Cauchy-Riemann operator by the sum of the indices of the operators $\overline{\partial}_{Z_\pm,\lambda_x}$ at the various boundary marked points which map to the switching components $L_{t,\pm}$ (and twists the determinant line by the determinant lines of the latter operators). Now, the index of $D'$ is determined by the Maslov index of the loop of Lagrangian subspaces along the completed boundary, which we abusively denote by $\mu(\beta)$. In our case, because the boundary conditions admit a graded lift with respect to the trivialization determined by the meromorphic volume form $\Omega_t$, the Maslov index $\mu(\beta)$ is twice the intersection number of $\beta$ with the divisor $D_0=\{xyz=0\}$.

Returning to discs with boundary punctures, it follows from the gluing formula for Cauchy-Riemann operators that the virtual dimension of $\mathcal{M}_{k+1}(L_t;\vec{a};\beta)$ is
$$n+\mu^{\mathrm{imm}}(\beta)+k-2,$$ where $n=\mathrm{dim}_\C M_t=4$, and $\mu^{\mathrm{imm}}(\beta)=\mu(\beta)-\sum \mathrm{ind}(\overline\partial_{Z_\pm,\lambda_{x_i}})$ is equal to $\mu(\beta)$ minus the number of boundary marked points mapped to switching components.
Noting that the grading of the portion of the Floer complex \eqref{eq:floercomplex} which corresponds to the switching components is shifted by one, and that when the output is on a switching component the degree of the pushforward map changes by two, it is easy to check that the operation $\mathfrak{m}_k^\beta$ (the portion of $\mathfrak{m}_k$ which counts discs in a given class $\beta$) has degree given by \eqref{eq:degmk}.

Finally, the equality between the Maslov indices of $\beta$ and its projection $\pi_*(\beta)$ to the base of the conic bundle $\pi:M_t\to\C^3$ follows from the fact that both are given by twice the intersection with the coordinate divisor $\{xyz=0\}$.
\end{proof}

\subsection{Maslov index 2 discs}
The algebraic structures on the Floer complex $CF(L_t)$ simultaneously respect two filtrations on the Floer complex: 
\begin{itemize}
\item by energy (as described in Appendix \ref{s:fukaya-immersed}), i.e., the valuation of elements of $CF(L_t)$ with respect to the Novikov parameter $T$;
\item by Maslov index, i.e., the cohomological grading on \eqref{eq:floercomplex}.
\end{itemize}
In our case these two filtrations coincide, since in Section \ref{s:construction} we constructed the Lagrangian immersion $L_t\looparrowright M_t$ to be monotone, i.e.,  symplectic area and Maslov index are proportional to each other. 

\begin{rem}
    In the absence of monotonicity, the filtration by Maslov index would be the most natural way to organize the calculation of the Floer cohomology of $L_t$, and it would still be the case that (for small $t$ at least) the Maslov index zero portion of the structure maps does not involve any deformation of the dg-algebra of differential forms by contributions from holomorphic discs. For the Floer theory argument, we just need positivity of Maslov index of disc classes whose energy is positive.
    
    Indeed, positivity of intersection with the divisor $D_0$ ensures that every holomorphic disc bounded by $L_t$ has non-negative Maslov index. Moreover, even in the absence of monotonicity it would still be the case that $L_t$ does not bound any non-constant Maslov index 0 discs for sufficiently small $t$. Indeed, if such discs existed for arbitrarily small $t$ then by Gromov compactness they would also exist for $t=0$. Such a disc would necessarily be contained inside a fiber of the conic bundle $\pi:M_0\to\C^3$, since its projection under $\pi$ would be a Maslov index 0 holomorphic disc bounded by the standard torus $\pi(L_0)=T^3_{\mathrm{std}}$, hence necessarily constant. However there are no such discs either, not even in the singular fibers of $\pi$, since $L_0$ is contained in the critical level $|u|=|v|$ of the $S^1$-action.
\end{rem}

 The rest of this section is devoted to the classification of families of Maslov index 2 discs on $L_t \looparrowright M_t$, equipped with the standard integrable complex structure. We begin by classifying Maslov index 2 discs with boundary on $L_0\looparrowright M_0^{\rm sm}$. Denote by \begin{align} \pi: M_0^{\rm sm} \to {\mb C}^3 \end{align} the restriction of the projection from ${\mb C}^5 \to {\mb C}^3$ to $M_0^{\rm sm}$. The projection of $L_0\looparrowright M_0^{\rm sm}$ under $\pi$ is the standard product Lagrangian three-torus $T^3_{\rm{std}}$ in $({\mb C}^3, \omega_{{\mb C}^3})$ cut out by \eqref{eq:LOprojectstandard}.  By Proposition \ref{prop:maslovgrading}, a Maslov index 2 disc in $M_0$ with boundary on $L_0$ projects under $\pi$ to a Maslov index 2 holomorphic disc in $\C^3$ with boundary on $T^3_{\rm{std}}$, so our starting point is the (by now classical) classification of the latter discs. Recall that
 the Maslov index two discs on $T^3_{\mathrm{std}}$ are the usual coordinate
discs, running parallel to one of the coordinate axes of $\C^3$. (Indeed, the total intersection number with the divisor $\{xyz=0\}$ being equal to one implies that the disc is constant along two of the coordinate projections.) More precisely, after fixing a boundary marked point at $1\in
\partial\mathbb D$ and a point
\[
(x_0,y_0,z_0)\in T^3_{\mathrm{std}},
\]
there are exactly three Maslov index two discs with boundary on $T^3_{\mathrm{std}}$ such that $f(1)=(x_0,y_0,z_0)$, given by
\begin{equation}
\label{eq:base-coordinate-discs}
\begin{aligned}
f_x(\zeta)&=(x_0\zeta,y_0,z_0),\\
f_y(\zeta)&=(x_0,y_0\zeta,z_0),\\
f_z(\zeta)&=(x_0,y_0,z_0\zeta).
\end{aligned}
\end{equation}
These families of discs are Fredholm regular, and the one-pointed evaluation maps are
diffeomorphisms; see \cite{cho-imrn} or \cite[Lemma~4]{auroux-r6}.
We denote their classes by $\bar{\beta}_x,\bar{\beta}_y,\bar{\beta}_z\in H_2(\mathbb{C}^3,T^3_{\mathrm{std}})$.

Now, we classify Maslov index $2$ discs bounding $L_0$ following \cite[Lemma 7]{auroux-r6}.

\begin{prop} \label{prop:classification of discs on L0}
Modulo reparametrization, the nonconstant
$J_{\mathrm{std}}$-holomorphic discs with boundary on $L_0$ and
 Maslov index two form four regular families
\[
\mathcal M(\beta_x)_{t=0},
\qquad
\mathcal M(\beta_y)_{t=0},
\qquad
\mathcal M(\beta_{z,u})_{t=0},
\qquad
\mathcal M(\beta_{z,v})_{t=0}.
\]
Their corners and intersections with $\{uv=0\}$ are as follows.
\begin{enumerate}
\item Discs in $\mathcal M(\beta_x)_{t=0}$ have three boundary corners. Their projections to $\mathbb C^3$ are discs in the class $\bar{\beta}_x$ and have no interior intersections with
$H_0=g_0^{-1}(0)$.

\item Discs in $\mathcal M(\beta_y)_{t=0}$ have two boundary corners. Their projections represent the class $\bar{\beta}_y$ and have no interior intersection with $H_0$.

\item Discs in $\mathcal M(\beta_{z,u})_{t=0}$ have one boundary corner. They project to a  disc in  the class $\bar{\beta}_z$, and meet $\{u=0\}\subset M_0$ transversely at one interior point.

\item Discs in $\mathcal M(\beta_{z,v})_{t=0}$ also have one boundary corner and project to a disc in the class $\bar{\beta}_z$. They meet
$\{v=0\}\subset M_0$ transversely at one interior point.
\end{enumerate}
\end{prop}

\begin{proof}
Proposition \ref{prop:maslovgrading} and the classification of discs on
$T^3_{\mathrm{std}}$ show that the projection of any disc under
consideration is one of the maps in \eqref{eq:base-coordinate-discs}.
Fix a point of the lifted boundary over $(x_0,y_0,z_0)$, away from the
double locus, and write its remaining coordinates as $(u_0,v_0)$. For the three projected discs, the functions
\[
h_\alpha=g_0\circ f_\alpha
\]
are
\begin{equation}
\label{eq:h-alpha}
\begin{aligned}
h_x(\zeta)
&=z_0\bigl(x_0^3z_0\zeta^3-y_0^2\bigr),\\
h_y(\zeta)
&=z_0\bigl(x_0^3z_0-y_0^2\zeta^2\bigr),\\
h_z(\zeta)
&=z_0\zeta\bigl(x_0^3z_0\zeta-y_0^2\bigr).
\end{aligned}
\end{equation}
Since $|x_0|=|y_0|=|z_0|=1$, the first function has three simple zeros on
$\partial\mathbb D$, the second has two, and the third has one simple
boundary zero and one simple interior zero at $\zeta=0$.

We first record the behavior at a boundary zero of $h_\alpha$.  Suppose $(u,v,f_\alpha)$ is
a lift to the total space and set
\[
q=\frac{u}{v}.
\]
Since $|y|=|z|=1$ on the boundary, the condition
$|\widetilde u|=|\widetilde v|$ implies $|u|=|v|$, so $|q|=1$ away from the corners.
Near a boundary zero of $h_\alpha$, choose a holomorphic half-disc
coordinate $s$, with the boundary contained in $\mathbb R$, so that 
\[
uv=g_0\circ f_\alpha=h_\alpha(s)
\]
has a simple zero at $s=0$. 
Since the boundary condition gives $|q|=1$ on the punctured real axis, Schwarz
reflection defines a holomorphic function on the punctured disc
by
\[
q^{\mathrm{ref}}(s)=
\begin{cases}
q(s),&\operatorname{Im}s\geq 0,\\[3pt]
\displaystyle\frac{1}{\overline{q(\overline s)}},
&\operatorname{Im}s<0.
\end{cases}
\]
From the fact $h_\alpha(s)$ has a simple zero and $u,v$ are bounded, $q$ has at worst a simple pole at $s=0$. But as $|q| = \frac{|u|}{|v|}= 1$ along the punctured real axis, we see that $q$ extends holomorphically over $s=0$ (and $|q(0)|=1$).

For $\alpha=x,y$, the functions $h_\alpha$ have no zero in the open disc. The maximum principle then implies that $q$ is constant: 
\[
q\equiv\lambda_0,  \quad 
\lambda_0=\frac{u_0}{v_0}.
\]
Consequently,
\begin{equation}
\label{eq:xy-lifts}
 u=(\lambda_0h_\alpha)^{1/2},
 \qquad
 v=(\lambda_0^{-1}h_\alpha)^{1/2}.
\end{equation}
The functions on the right have no interior zeros, so the square roots
exist on $\mathbb D$; their signs are fixed by $u(1)=u_0$ and $v(1)=v_0$.
This gives one lift of $f_x$ and one lift of $f_y$ through the chosen
boundary point.  The simple zeros of $h_\alpha$ along the boundary give, respectively, three
and two corners.

For $\alpha=z$, the equation $uv=h_z$ has a simple zero at $\zeta=0$.
Exactly one of $u$ and $v$ vanishes there, and it vanishes simply.  Thus
$q$ has either a simple zero or a simple pole at the origin.  In the first
case $q/\zeta$ and its inverse are holomorphic and have modulus one on the
boundary; in the second case the same holds for $\zeta q$ and its inverse.
The maximum principle then gives
\[
q=\lambda_0\zeta
\qquad\text{or}\qquad
q=\lambda_0\zeta^{-1}.
\]
The two possible lifts are therefore
\begin{equation}
\label{eq:z-u-lift}
\begin{aligned}
u_{z,u} =\bigl(\lambda_0\zeta h_z\bigr)^{1/2},\quad v_{z,u} =\bigl(\lambda_0^{-1}\zeta^{-1}h_z\bigr)^{1/2},
\end{aligned}
\end{equation}
and
\begin{equation}
\label{eq:z-v-lift}
\begin{aligned}
u_{z,v} =\bigl(\lambda_0\zeta^{-1}h_z\bigr)^{1/2},\quad v_{z,v} =\bigl(\lambda_0^{-1}\zeta h_z\bigr)^{1/2}.
\end{aligned}
\end{equation}
The functions under the square roots have only even-order interior zeros, and
the choice of square root is again determined by the values of $u$ and $v$ at $\zeta=1$.  In
\eqref{eq:z-u-lift}, $u_{z,u}$ has one simple zero at the origin and
$v_{z,u}$ is nonzero there.  In \eqref{eq:z-v-lift}, the roles are
reversed.  The remaining zero of $h_z$ lies on the boundary and gives one
corner.  This finishes the proof.
\end{proof}

Our next task is to show that the moduli spaces of these Maslov index $2$ discs are transversely cut out.

\begin{prop} \label{ref:regularitydiscsL0}
The four families of Maslov index two discs in Proposition \ref{prop:classification of discs on L0} are Fredholm regular. 
\end{prop}
\begin{proof}
We let $F$ be one of the discs and $f=\pi\circ F$ be its projection. We puncture both $F$ and $f$ at the same corner points $p_1,\cdots,p_r$ on the boundary of the domain. For the first part of our argument, we regard these points as fixed on the domain. Let $C$ denote the clean double locus upstairs, and put $K=H_0\cap T^3_{\mathrm{std}}.$
Then $K$ is a real hypersurface of $T^3_{\mathrm{std}}$, and
$$\pi|_C:C\longrightarrow K$$
is a diffeomorphism. At a puncture, the limiting value is allowed to move in $C$ upstairs and in $K$ downstairs. We use standard weighted Fredholm spaces for cleanly immersed boundary conditions. For details concerning asymptotic analysis and Fredholm theory in the setting of clean intersections, see for instance \cite[Theorems~3.1 and~5.10]{Schmaeschke}. Near a puncture choose a half-disc coordinate $s$ and write: 
\begin{align*}
s=e^{-\tau+i\theta},
\qquad
\tau\geq 0,\quad 0\leq\theta\leq\pi.
\end{align*}
Fix $p>2$, and choose a sufficiently small positive exponential weight. The domain is obtained from the corresponding weighted $W^{1,p}$-space by adjoining cut-off extensions of the limiting vectors tangent to $C$, respectively $K$; the target is the associated weighted $L^p$-space of $(0,1)$-forms. Concretely, in our case, by the explicit lifting formulas \eqref{eq:xy-lifts}--\eqref{eq:z-v-lift}, if $s$ is centered at a corner then
\begin{align*}
u=s^{1/2}b(s),
\qquad
v=s^{1/2}c(s),
\end{align*}
where $b$ and $c$ are non-vanishing holomorphic functions near zero. Thus the natural decay rate along each end is $e^{-\tau/2}$, and we choose the exponential weight smaller than this rate. Denote the resulting operators by $D_F$ and $D_f^K$.

We first consider the projected problem. Removal of singularities identifies $\ker D_f^K$ with the holomorphic sections for the ordinary coordinate-disc problem which satisfy
\begin{align}
\eta(p_j)\in T_{f(p_j)}K,
\qquad j=1,\ldots,r .
\end{align}
The ordinary coordinate-disc problem for $(\C^3,T^3_{\mathrm{std}})$ is regular and has index five: the nonconstant coordinate contributes three real kernel directions and each of the two constant coordinates contributes one; compare \cite[Lemma~4]{auroux-r6}. 

Each condition above imposes one real constraint, since $K\subset T^3_{\mathrm{std}}$ has codimension one. Hence
\begin{align}
\operatorname{ind}(D_f^K)=5-r .
\end{align}
The conditions are independent on the ordinary kernel. Indeed, if $X$ is an infinitesimal automorphism of the disc, then $\eta=df(X)$ is an element of the ordinary kernel, and
\[
dg_0\bigl(\eta(p_j)\bigr)
=
d(g_0\circ f)_{p_j}\bigl(X(p_j)\bigr).
\]
The zeros of $g_0\circ f$ on the boundary are simple, and, since $r\leq 3$, infinitesimal automorphisms of the disc can prescribe independently the tangent vectors $X(p_j)\in T_{p_j}\partial D$. It follows that
\begin{align}
\dim\ker D_f^K=5-r ,
\end{align}
so the projected punctured problem is regular.

We now compare with the problem upstairs. Projection sends a solution of the linearized equation upstairs to one downstairs, and hence gives a map
\begin{align}
\ker D_F\longrightarrow \ker D_f^K .
\label{eq:kernel-projection}
\end{align}
We briefly comment on why this is well defined on the relevant function spaces. If a section upstairs has limiting value $\xi_\infty\in TC$, we take the cut-off extension of $d\pi(\xi_\infty)\in TK$ downstairs to be the projection of the corresponding cut-off
extension upstairs. It is also clear that $d\pi$ preserves the exponential decay conditions (because it is a restriction of a linear projection). Thus \eqref{eq:kernel-projection} is well defined. 

We claim that the kernel of \eqref{eq:kernel-projection} is one-dimensional. Away from the punctures, $u$ and $v$ do not vanish simultaneously, and the kernel of $d\pi$ is the holomorphic line generated by
\[
Z=u\partial_u-v\partial_v .
\]
Hence any element of the kernel of \eqref{eq:kernel-projection} is of the form
\[
\xi=aZ=(au,-av,0,0,0),
\]
where $a$ is holomorphic and has purely imaginary boundary values. At the interior intersection with $H_0$ in either $z$-family, one of $u,v$ is nonzero, so $a$ extends holomorphically across that point.

At a boundary puncture, $d\pi|_{TC}$ is injective. Consequently, a section in the kernel of \eqref{eq:kernel-projection} has zero limiting value there. Since $p>2$, weighted Sobolev embedding gives
$$\xi=O(e^{-\delta\tau})$$
for the chosen positive weight $\delta$. Since $Z$ vanishes at the rate $e^{-\tau/2}$ fixed above, it follows that
$$ a=O\bigl(e^{(1/2-\delta)\tau}\bigr) =O\bigl(|s|^{\delta-1/2}\bigr).$$
After Schwarz reflection, $a$ is holomorphic on a punctured disc and grows strictly more slowly than a simple pole. The singularity is therefore removable. Filling in all the punctures, $a$ is holomorphic on the disc and has purely imaginary boundary values, hence is a purely imaginary constant.

Conversely, the circle action
$$(u,v)\longmapsto(e^{i\vartheta}u,e^{-i\vartheta}v)$$
preserves $M_0$ and $L_0$ and fixes the projected disc, so its infinitesimal generator $iZ$ lies in $\ker D_F$ and maps to zero under \eqref{eq:kernel-projection}. It follows that
\begin{align}
\ker\!\left(\ker D_F\longrightarrow\ker D_f^K\right)
=
\mathbb R\, iZ .
\label{eq:kernel-of-projection}
\end{align}
In particular,
$$ \dim\ker D_F \leq \dim\ker D_f^K+1=6-r .$$

On the other hand, for the punctured problem with the $r$ switching points fixed, the index calculation from Section \ref{section:Maslovindices} gives
$$\operatorname{ind}(D_F)=4+\mu(\beta)-r=6-r,$$
since all the discs under consideration have Maslov index $\mu(\beta)=2$. 
The preceding inequality therefore forces
$$\dim\ker D_F=6-r,\qquad \operatorname{coker}D_F=0.$$
Thus the fixed-puncture problem is regular.

To conclude, we allow the punctures to move. The corresponding universal linearized operator is still surjective, since its restriction to variations of the map is $D_F$. Allowing the $r$ punctures to vary contributes $r$ real parameters. Since the projected coordinate disc is injective, the reparametrization action is free, and quotienting by $\operatorname{Aut}(D)$ removes three dimensions. Hence the unparametrized moduli spaces have the expected dimension $(6-r)+r-3=3.$ This proves Fredholm regularity of the four families appearing in Proposition~\ref{prop:classification of discs on L0}.
\end{proof}

Next, we discuss the evaluation maps from the moduli spaces.

\begin{lemma} Let $L_0^\circ$ denote the complement, in the source of the immersion, of the two preimages of its double locus. For each family of discs from Proposition~\ref{prop:classification of discs on L0}:
\begin{enumerate}
\item with one additional ordinary boundary marked point, evaluation at that point is a diffeomorphism onto $L_0^\circ$;
\item with one corner distinguished and no additional ordinary marked points, evaluation at that corner is a principal $S^1$-bundle over the corresponding switching component $L_{0,+}$ or $L_{0,-}$.
\end{enumerate}
In particular, these evaluation maps are submersions. \end{lemma}
\begin{proof}
Let's add in one ordinary boundary marked point. The resulting moduli space then has dimension four. Given $q\in L_0^\circ$, its projection $\pi(q)\in T^3_{\mathrm{std}}$ determines, in each of the four families, the unique corresponding coordinate disc with the marked point mapping to $\pi(q)$. The lifting calculation in Proposition~\ref{prop:classification of discs on L0} then gives a unique lift through $q$. This construction depends smoothly on $q$, and therefore gives a smooth inverse to the evaluation map. Hence
\[
\operatorname{ev}:\mathcal M_1(\beta)\longrightarrow L_0^\circ
\]
is a diffeomorphism and in particular a submersion.

Finally, consider the moduli space in which one of the corner points is marked. Evaluation at that marked corner gives a map to the corresponding switching component. The marked corner determines a point of the switching component, hence a point of $K$ under $\pi$, and this in turn determines the projected coordinate disc, up to reparametrization. Once the projected disc is fixed, its lifts (within a given family in the case of $z$-discs) form precisely one orbit of the circle action
$$(u,v)\longmapsto (e^{i\vartheta}u,e^{-i\vartheta}v).$$
This action is free on the moduli space. Choosing the phase of a nonzero fiber coordinate at an auxiliary boundary point gives smooth local trivializations. Thus, near every point of the moduli space, corner evaluation is identified with the projection
$U\times S^1\longrightarrow U$ for an open set $U$ in the corresponding switching component. It follows that evaluation at the marked corner is a principal $S^1$-bundle over $L_{0,+}$ or $L_{0,-}$. This proves that the evaluation maps are submersive as claimed.
\end{proof}

\begin{cor}
\label{prop:classification-discs-Lt}
 For all sufficiently small $t>0$, the following hold: \vskip 5 pt
 
(i) the four families of Maslov index two discs from Proposition \ref{prop:classification of discs on L0} deform to four regular families of discs on $L_t$:
\[
\mathcal M(\beta_x)_{t},\qquad
\mathcal M(\beta_y)_{t},\qquad
\mathcal M(\beta_{z,u})_{t},\qquad
\mathcal M(\beta_{z,v})_{t}.
\]

(ii) Every Maslov index two disc on $L_t$ with at most one corner belongs to one of the $z$-families.
 \end{cor}

\begin{proof}
For (i), use Lemma~\ref{lemma:moser} to identify a fixed neighborhood of the union of the four families at $t=0$ with a neighborhood in $M_t$, and pull back the standard complex structure.  This gives a smooth family of almost complex structures converging to $J_{\mathrm{std}}$ at $t=0$.  Proposition \ref{ref:regularitydiscsL0} and the implicit-function theorem then
produce unique nearby deformations of all four one-pointed moduli spaces. 

For (ii), to exclude additional discs, suppose that $t_k\to0$ and that we are given a sequence of Maslov index two discs $f_k$ with at most one corner, none belonging to either of the $z$-families. Two of $x,y,z$ are zero-free on each disc and hence uniformly bounded away from zero by the maximum principle, so the limit avoids the singular locus of $M_0$. Gromov compactness now produces a limiting disc $f_\infty$ with boundary on $L_0$. Regularity and local uniqueness then imply that $f_k$ belongs to its deformation for all sufficiently large
$k$, a contradiction.
\end{proof}

\begin{lemma}\label{lem:signs}
    There exists an orientation-reversing diffeomorphism between the moduli spaces $\mathcal{M}(\beta_{z,u})_{t=0}$ and $\mathcal{M}(\beta_{z,v})_{t=0}$,
    and likewise for the moduli spaces with one additional ordinary boundary marked point, under which the evaluation maps at the corner point agree, and the evaluation maps at the additional ordinary boundary point agree up to an orientation-preserving diffeomorphism of $L_0$.
\end{lemma}

\begin{proof}
    The complements of the divisors $D_u=\{xy=0\}\cup\{u=z=0\}$ and $D_v=\{xy=0\}\cup\{v=z=0\}$ in $M_0$ can be identified with each
    other via the diffeomorphism $\Phi:M_0-D_v \to M_0-D_u$ defined by
    $$\Phi(x,y,z,u,v)=(x,y,z,\tfrac{y^2}{x^3z}u,\tfrac{x^3z}{y^2}v).$$
    Note that $\Phi$ is well-defined along $z=0$ (assuming $v\neq 0$), since 
    $z^{-1}u=(x^3z-y^2)v^{-1}$.
    Moreover, when $|x|=|y|=|z|=1$, $\Phi$ rescales $u$ and $v$ by unit complex numbers while preserving their product, so $\Phi(L_0)=L_0$. 
    
    The discs in the family $\mathcal{M}(\beta_{z,u})_{t=0}$ avoid $D_v$ (since $x=x_0$ and $y=y_0$ are
    constant, and $v_{z,u}$ as given by \eqref{eq:z-u-lift} 
    does not have a zero at $\zeta=0$). Along such a disc, the multiplicative factor by which $\Phi$ rescales the $u$ and $v$ coordinates is given by
    $\tfrac{x^3z}{y^2}=\tfrac{x_0^3z_0}{y_0^2}\zeta=\zeta/\zeta_0$, where $\zeta_0=\tfrac{y_0^2}{x_0^3z_0}\in S^1$ is the domain coordinate that corresponds to the boundary corner. Comparing \eqref{eq:z-u-lift} and \eqref{eq:z-v-lift}, we find that $\Phi$ maps the holomorphic discs in the $\mathcal{M}(\beta_{z,u})_{t=0}$ family to those in the $\mathcal{M}(\beta_{z,v})_{t=0}$ family. More precisely, the mapping between the two moduli spaces preserves the constants $x_0,y_0,z_0$, and multiplies $\lambda_0^{1/2}$ by the unit complex number $\zeta_0=\tfrac{y_0^2}{x_0^3z_0}$. Thus, $\Phi$ induces a diffeomorphism between the two moduli spaces, under which the evaluation maps at the corner point ($\zeta=\zeta_0$) agree (since the $x,y,z$ coordinates are preserved by $\Phi$, and $u=v=0$ at such a point), while the evaluation maps at the other marked point ($\zeta=1$) differ by $\Phi_{|L_0}$, which acts in an orientation-preserving manner by $(x,y,z)$-dependent rotations of the $u$ and $v$ coordinates. 
    
    The last remaining step is to show that the orientations of the two moduli spaces disagree with each other under the action of $\Phi$.
    Recall that the spin structure on $L_0$ determines a homotopy class of trivialization of $TL_0$ along the smooth portion of the boundary of each disc in either of the two families, which gets completed to a trivialized loop of Lagrangian planes by inserting the path $\lambda_{f(\zeta_0)}$ at the corner point $f(\zeta_0)\in L_{0,\pm}$. (See the discussion in the proof of Proposition \ref{prop:maslovgrading}.)  Now, $\Phi$ maps the corner point $f(\zeta_0)$ to itself, and its differential at $f(\zeta_0)$ is also the identity (since the points where $u=v=0$ are critical points of $\frac{x^3z}{y^2}$ on $M_0$). Thus, $\Phi$ fixes the path $\lambda_{f(\zeta_0)}$. Meanwhile, the boundaries of $f$ and $\Phi\circ f$ running from $f(\zeta_0)$ to itself differ by one orbit of the $S^1$-action rotating $u$ and $v$ in opposite directions. This loop bounds a disc in the domain of the Lagrangian immersion $L_0$, so every spin structure restricts to the ``bounding'' (or non-trivial) spin structure on the $S^1$-orbit; in other terms, the spin trivialization of $TL_0$ along the boundary of $\Phi\circ f$ differs from the image under $\Phi$ of the trivialization along the boundary of $f$ by the nontrivial element of $\pi_1SO(4)$. Using the standard fact that a change in boundary spin trivialization reverses the orientation of the moduli space (cf.\ \cite[Lemma 3.58]{fukaya-immersed} and \cite[Proposition 8.1.7]{FOOO_Book}), it follows that the map from $T_f \mathcal{M}(\beta_{z,u})_{t=0}$ to $T_{\Phi\circ f}\mathcal{M}(\beta_{z,v})_{t=0}$ induced by $\Phi$ is orientation-reversing.
\end{proof}

\subsection{Floer cohomology computation}
Let $\hbar>0$ be the common area of the Maslov-index-two discs. Monotonicity identifies the area of
an index-$2\ell$ disc with $\ell\hbar$. Thus  operations can be expanded according to their Novikov valuation: 
\begin{align*}
 m_k=\sum_{\ell\geq0}T^{\ell\hbar}m_{k,\ell},
 \qquad \deg m_{k,\ell}=2-k-2\ell.
\end{align*}
The zero-energy topological piece of the complex is
\begin{align}
 C^j=\Omega^j(L_t)\oplus\Omega^{j-1}(L_{t,+})
                      \oplus\Omega^{j-1}(L_{t,-}),
 \qquad m_{1,0}=d_{\mathrm{dR}},\end{align}
with the orientation-line trivializations fixed by the spin structure.
Its cohomology is
\[
 \mathcal{A}=H^*(S^2\times T^2;\mathbb R)
     \oplus H^*(T^2;\mathbb R)U
     \oplus H^*(T^2;\mathbb R)V,
 \qquad |U|=|V|=1.
\]
Here $U,V$ are represented by the constant functions on the switching
components. Let $a,b$ be a basis of $H^1(T^2;\mathbb R)$, and let
$s\in H^2(S^2;\mathbb R)$ satisfy $\int_{S^2}s=1$. We regard these
as classes in $\mathcal{A}$. 

\begin{lemma}\label{redfloer:constant-product}
One has $m_{2,0}(U,V)=\pm s$. The unital algebra $(\mathcal{A},m_{2,0})$ is
therefore generated by $a,b,U,V$.
\end{lemma}

\begin{proof}
The constant-triangle calculation for the immersed sphere gives
$m_{2,0}(U,V)=\pm s$; see \cite[\S3.1, immediately after the proof
of Lemma~3.3]{HKL23}. In the local product model for $L_t$, this
calculation is tensored with the cup product on $H^*(T^2;\mathbb R)$.
As above, the classes $a,b$ generate the torus factor while $U,V$ and their product generate the sphere and switching summands. The assertion follows.
\end{proof}

\begin{prop}\label{redfloer:low-operations}
One has $m_0=0$. For the chosen spin structure, the map induced by
$m_{1,1}$ on $\mathcal{A}^1$ is zero.
\end{prop}
\begin{proof}
We use our explicit computations of the moduli spaces to carry out the computation. One point to mention is that $\mathcal{M}_1(\beta)$ is a compact manifold with boundary, whose boundary is a principal $S^1$-bundle over the switching components. In particular, the evaluation map fails to be submersive onto $L_t$ on the boundary so that we cannot apply Proposition \ref{prop:kuranishi=classical} directly. Nevertheless, we can construct a Kuranishi structure on $\mathcal{M}_1(\beta)$ by stabilizing via $\mathrm{ev}^* TL$. When integrating along the fiber, as the obstruction bundle is obtained via pullback and $\mathrm{ev}: \mathcal{M}_1(\beta) \to L_t$ is a diffeomorphism after collapsing the fibers along the boundary, the computation is reduced to wedge product on the de Rham cohomology of $L_t$ when dealing with the situation where the output lies on the ordinary component (i.e., away from the switching components).

The coefficient $m_{0,\ell}$ has degree $2-2\ell$, so only $\ell=1$
can contribute.  Every Maslov-index-two disc in Proposition \ref{prop:classification of discs on L0} has a corner. Since $m_0$ has no inputs, such a corner would have to be the output; hence only the one corner $z$-families can occur.  Their output
lies on a switching component, whereas the switching summands of
$CF^0(L_t)$ vanish. Then Corollary \ref{prop:classification-discs-Lt} shows that, for small $t>0$, these are all the Maslov-index-two possibilities.  Hence $m_0=0$.

Now take a closed representative of one of $a,b,U,V$.  On $\mathcal{A}^1$, the
term $m_{1,\ell}$ has output degree $2-2\ell$; hence that only the case $\ell=1$ contributes. The output of $m_{1,1}$ on each degree-one generator is not over the immersed locus, since $CF^0(L_t)=\Omega^0(L_t)$. For inputs $a$ or $b$ not on the switching component, neither marked point can therefore be a corner, whereas every Maslov-index-two disc in the classification has a corner. Therefore the differential vanishes on such inputs. For a switching input, the only possibilities are the two one corner $z$-families. Both one-corner $z$-families make the same jump and correspond to the same input. They have the same area $\hbar$ and opposite signs by Lemma \ref{lem:signs}, so their contributions cancel.    Therefore, $m_{1,1} = 0$ on $\mathcal{A}^1$.
\end{proof}

Since all positive energies are
multiples of $\hbar$, the operations are defined over the discrete
Novikov subring
$$ \Lambda_{\hbar}=\mathbb R[[T^{\hbar}]]\subset\Lambda_0.$$
Filter $CF(L_t;\Lambda_{\hbar})$ by
$$ F^pCF=T^{p\hbar}CF(L_t;\Lambda_{\hbar}).$$
Since $m_0=0$, the operation $m_1$ is a differential and preserves this
complete filtration.  The associated spectral sequence has
\[
 E_1=A\otimes_{\mathbb R}\operatorname{gr}\Lambda_{\hbar}.
\]
The $A_\infty$ relation involving $m_1$ and $m_2$ makes this a multiplicative spectral sequence; in particular, every differential $d_r$ is a derivation for the product induced by $m_{2,0}$.

\begin{proof}[Proof of Theorem~\ref{thm:nondisplaceable}]
The first differential is induced by the coefficient $m_{1,1}$.
Proposition~\ref{redfloer:low-operations} shows that it vanishes on
$a,b,U,V$.  By Lemma~\ref{redfloer:constant-product}, those classes
generate $E_1$ as a unital algebra over
$\operatorname{gr}\Lambda_{\hbar}$; since $d_1$ is a derivation, it
follows that $d_1=0$.

Suppose inductively that $d_1,\ldots,d_{r-1}$ vanish.  Then
$E_r=E_1$, and the differential $d_r$ has cohomological degree
$1-2r$.  Hence, for $r\geq2$,
$$ d_r(a),\ d_r(b),\ d_r(U),\ d_r(V)\in A^{2-2r}=0.$$
Again using multiplicativity and degree-one generation, we obtain
$d_r=0$.  Thus the spectral sequence degenerates at $E_1$. In particular, after extending scalars to the universal Novikov field $\Lambda$ the unit survives and the Floer cohomology is nonzero.  
Proposition \ref{prop:reviewnondisplace} then implies that $L_t$ is Hamiltonian non-displaceable.
\end{proof}

 \appendix

\section{Some lemmas on plurisubharmonic functions}\label{append:A}

\begin{lemma}\label{lemma:regularized-maximum}
Let $U$ be an open subset of a complex manifold. Let $f,g$ be smooth
strictly plurisubharmonic functions on $U$, let $K_1\subset U$ be a
compact domain, and let $K_0\subset\operatorname{int}(K_1)$ be compact.
Suppose that, for some $\epsilon>0$,
\[
f\geq g+2\epsilon
\quad\text{on }K_0,
\qquad
g\geq f+2\epsilon
\quad\text{on }\partial K_1.
\]
Then there is a smooth strictly plurisubharmonic function on a
neighborhood of $K_1$ which agrees with $f$ near $K_0$ and with $g$
near $\partial K_1$.
\end{lemma}

\begin{proof}
Choose a smooth convex function
$\rho_\epsilon\colon\mathbb R\to\mathbb R$ such that
\[
\rho_\epsilon(s)=|s|
\quad\text{for }|s|\geq\epsilon,
\qquad
|\rho_\epsilon'(s)|\leq 1.
\]
Set
\[
\operatorname{rmax}_\epsilon(f,g)
=
\frac12\bigl(f+g+\rho_\epsilon(f-g)\bigr).
\]
Writing $h=f-g$, we have
\begin{align*}
\sqrt{-1}\,\partial\ov{\partial}
\operatorname{rmax}_\epsilon(f,g)
={}&
\frac{1+\rho_\epsilon'(h)}{2}
\sqrt{-1}\,\partial\ov{\partial}f
+
\frac{1-\rho_\epsilon'(h)}{2}
\sqrt{-1}\,\partial\ov{\partial}g
\\
&+
\frac{\rho_\epsilon''(h)}{2}
\sqrt{-1}\,\partial h\wedge\ov{\partial}h.
\end{align*}
The coefficients in the first line are nonnegative and add to one,
and the last term is semipositive. Hence the regularized maximum is
strictly plurisubharmonic. The stated inequalities and compactness
imply that it agrees with $f$ near $K_0$ and with $g$ near
$\partial K_1$.
\end{proof}

\begin{lemma}\label{lemma:convex-interpolation}
Let $A,B>0$ and let $a,\delta\in\mathbb R$ satisfy
\[
2Ba+2\delta>0.
\]
Then there exist $b<a$, a constant $c\in\mathbb R$, and a smooth
function $h\colon\mathbb R\to\mathbb R$ with $h''>0$ such that
\[
h(r)=\frac{A}{2}e^{2r}+c
\quad\text{for }r\leq b,
\qquad
h(r)=Br^2+2\delta r
\quad\text{for }r\geq a.
\]
\end{lemma}

\begin{proof}
Choose $b<a$ sufficiently negative that
\[
\Delta:=2Ba+2\delta-Ae^{2b}>0.
\]
Choose a smooth positive function $\eta$ on $[b,a]$ such that
\[
\eta(r)=2Ae^{2r}
\quad\text{near }b,
\qquad
\eta(r)=2B
\quad\text{near }a,
\qquad
\int_b^a\eta(r)\,dr=\Delta.
\]
Such a function exists: first choose the neighborhoods of $b$ and $a$
small enough that their prescribed contributions have total integral
less than $\Delta$, and then add a positive bump supported in the
interior to obtain the required integral.

Define
\[
p(r)=
\begin{cases}
Ae^{2r}, & r\leq b,\\[3pt]
Ae^{2b}+\displaystyle\int_b^r\eta(s)\,ds, & b\leq r\leq a,\\[8pt]
2Br+2\delta, & r\geq a.
\end{cases}
\]
The choices of $\eta$ and $\Delta$ imply that $p$ is smooth and
$p'(r)>0$ everywhere. Now define $h$ by
\[
h(r)=Br^2+2\delta r
\quad\text{for }r\geq a,
\]
and extend it to $r<a$ by the equation $h'=p$. Then $h''=p'>0$.
For $r\leq b$, one has $h'(r)=Ae^{2r}$, so
\[
h(r)=\frac{A}{2}e^{2r}+c
\]
for a constant $c$.
\end{proof}

We now return to the setting of Section \ref{s:construction}. Set
\[
\Omega:=({\mb C}^*)^3_{x,y,z}\times {\mb C}^2_{u,v},
\] and recall the K\"ahler potentials $\phi$ and $F^{std}$ defined in \eqref{eqn:transported-product-potential}
and \eqref{eqn:standard-potential}, respectively. Also
let \begin{align*} \alpha_\kappa = \frac12|w|^2\,d\arg w+ 
\frac{\kappa}{2}|w-1|\,d\arg(w-1),\quad \mathcal A_\gamma=\int_\gamma\alpha_\kappa. \end{align*}

\begin{lemma}\label{lemma:global-separated-potential}
Write
\[
r_x=\log|x|,
\qquad
r_y=\log|y|,
\qquad
r_z=\log|z|,
\qquad
|r|^2=r_x^2+r_y^2+r_z^2.
\]
Fix $R,A,B,C_u,C_v>0$ such that
\[
A\kappa>\max\{C_u,C_v\}.
\]
Choose constants $\delta_x,\delta_y,\delta_z$ satisfying
\[
\delta_\zeta>B(R+1),
\qquad
\zeta=x,y,z,
\]
and define
\[
G_\delta
=
B|r|^2+2\delta_xr_x+2\delta_yr_y+2\delta_zr_z
+
\frac{C_u}{2}|u|^2+
\frac{C_v}{2}|v|^2.
\]
Then there is a smooth strictly plurisubharmonic function
$H\colon{\mb C}^5\to\mathbb R$ such that
\[
H=G_\delta
\]
on a neighborhood of $\{|r|\leq R\}$ and
\[
H-AF^{\rm std}\longrightarrow-\infty
\]
as $|(x,y,z,u,v)|\to\infty$.
\end{lemma}

\begin{proof}
Set $a=-(R+1)$. For each $\zeta=x,y,z$, apply
Lemma~\ref{lemma:convex-interpolation} with $\delta=\delta_\zeta$.
This is possible because
\[
2Ba+2\delta_\zeta
=
-2B(R+1)+2\delta_\zeta
>0.
\]
We obtain a smooth function $h_\zeta$ with $h_\zeta''>0$ such that
\[
h_\zeta(r)=\frac{A}{2}e^{2r}+c_\zeta
\quad\text{for }r\ll0,
\qquad
h_\zeta(r)=Br^2+2\delta_\zeta r
\quad\text{for }r\geq a.
\]
Define on $\Omega$
\[
H
=
\sum_{\zeta=x,y,z}h_\zeta(\log|\zeta|)
+
\frac{C_u}{2}|u|^2+
\frac{C_v}{2}|v|^2.
\]
Near $\zeta=0$, the corresponding summand is exactly
\[
\frac{A}{2}|\zeta|^2+c_\zeta,
\]
so $H$ extends smoothly across the coordinate hyperplanes. For
$\zeta\neq0$,
\[
\sqrt{-1}\,\partial\ov{\partial}
\bigl(h_\zeta(\log|\zeta|)\bigr)
=
\frac{h_\zeta''(\log|\zeta|)}{4|\zeta|^2}
\sqrt{-1}\,d\zeta\wedge d\ov{\zeta}.
\]
Thus the extension is strictly plurisubharmonic.

If $|r|\leq R$, then $r_\zeta\geq-R>a$ for every $\zeta$, so
$H=G_\delta$ on a neighborhood of this set. Finally, for each
$\zeta=x,y,z$, the function
\[
h_\zeta(\log|\zeta|)-\frac{A}{2}|\zeta|^2
\]
extends continuously over $\zeta=0$, is bounded above, and tends to
$-\infty$ as $|\zeta|\to\infty$. Moreover,
\[
C_u-A\kappa<0,
\qquad
C_v-A\kappa<0.
\]
Along every sequence escaping to infinity in ${\mb C}^5$, at least
one coordinate has unbounded modulus. The corresponding term tends
to $-\infty$, while all remaining terms are bounded above. Hence
\[
H-AF^{\rm std}\longrightarrow-\infty.
\]
\end{proof}

We can now state and prove the following more precise version of Proposition \ref{prop:ambient-kahler-potential}.

\begin{prop}
\label{prop:ambient-kahler-potential-detailed}
There is a constant \(E_0>0\) such that, for every \(E>E_0\),
there exist a smooth strictly plurisubharmonic function
\[
F_E\colon {\mb C}^5\longrightarrow{\mb R}
\]
and constants \(A_E,C_E>0\) with the following properties:
\begin{enumerate}
\item on a neighborhood of \(L_0\),
\begin{equation}\label{eqn:local-monotone-potential}
F_E
=
\phi
+2\delta_x\log|x|
+2\delta_y\log|y|
+2\delta_z\log|z|,
\end{equation}
where
\begin{equation}\label{eqn:monotone-deltas}
\begin{aligned}
\delta_x&=\frac{E-3\mathcal A_\gamma}{2\pi}-1/2,\\
\delta_y&=\frac{E+2\mathcal A_\gamma}{2\pi}-1/2,\\
\delta_z&=\frac{E-\mathcal A_\gamma}{2\pi};
\end{aligned}
\end{equation}
\item
\[
F_E=A_EF^{\rm std}-C_E
\]
outside a compact subset of \({\mb C}^5\);
\item if
\[
\omega_{\mathbb{C}^n}=dd^cF_E,
\qquad
\omega_0=\omega_{\mathbb{C}^n}|_{M_0^{\rm sm}},
\]
then \(L_0\looparrowright M_0^{\rm sm}\) is a clean immersed
monotone Lagrangian. More precisely, for every admissible class
\(\beta\),
\begin{equation}
\int_\beta\omega_0=\frac E2\,\mu(\beta),
\end{equation}
\end{enumerate}
\end{prop}

\begin{proof}

Set
\[
\phi_\delta
=
\phi+2\delta_xr_x+2\delta_yr_y+2\delta_zr_z,\quad G_\delta
=
B|r|^2+2\delta_xr_x+2\delta_yr_y+2\delta_zr_z
+\frac{C_u}{2}|u|^2+\frac{C_v}{2}|v|^2.
\]

The difference $Q:=G_\delta-\phi_\delta$ is independent of the
logarithmic shifts. We may choose $C_u,C_v$ so that
the coefficients of $|u|^2$ and $|v|^2$ in $Q$ are at least one
throughout $|r|\leq 1$. Then
$Q\geq B|r|^2+|u|^2+|v|^2-M$ there, for a constant $M$
independent of $B$ and of the logarithmic shifts. Since $r=0$
on $L_0$, choose $C_K>\sup_{L_0}Q+3$ independently of $B$.
Choose $S>0$ larger than both $C_K+M+3$ and
$\sup_{L_0}(|u|^2+|v|^2)$, take $B>S$, and set
$K_1=\{B|r|^2+|u|^2+|v|^2\leq S\}\subset\Omega$.
Then $L_0\subset\operatorname{int}(K_1)$, $K_1\subset\{|r|<1\}$,
and $Q>C_K+3$ on $\partial K_1$. Taking $K_0$ to be a sufficiently
small compact neighborhood of $L_0$ gives
\begin{equation}\label{eqn:uniform-separation}
\sup_{K_0}Q+2\epsilon
<
C_K
<
\inf_{\partial K_1}Q-2\epsilon
\end{equation}
with $\epsilon=1/2$. Now choose the shifts by \eqref{eqn:monotone-deltas}. After increasing
\(E_0\) we may assume that
\[
\delta_\zeta>2B,
\qquad
\zeta=x,y,z.
\]
Choose also
\[
A_E>\frac{\max\{C_u,C_v\}}{\kappa}.
\]
The preceding extension lemma then gives a smooth strictly
plurisubharmonic function \(H_E\) on \({\mb C}^5\) which agrees with
\(G_\delta\) near \(K_1\) and satisfies
\[
H_E-A_EF^{\rm std}\longrightarrow-\infty
\]
at infinity.

Apply Lemma \ref{lemma:regularized-maximum} on \(K_1\) to
\(\phi_\delta\) and \(H_E-C_K\). By
\eqref{eqn:uniform-separation}, the resulting function agrees with
\(\phi_\delta\) near \(K_0\) and with \(H_E-C_K\) near
\(\partial K_1\). Extend the resulting function by $H_E-C_K$ and take its regularized
maximum with $A_EF^{\rm std}-C_E$. For $C_E$ sufficiently large,
this agrees with $\phi_\delta$ near $L_0$, while the estimate at
infinity ensures agreement with the shifted quadratic potential outside a compact set. This gives the desired function $F_E$.

It remains to verify monotonicity. Let
\[
\lambda_E=d^cF_E.
\]
On a neighborhood of \(L_0\), equation
\eqref{eqn:local-monotone-potential} gives
\begin{equation}\label{eqn:primitive-shift}
\lambda_E
=
\lambda_{\rm prod}
+\delta_x\,d\arg x
+\delta_y\,d\arg y
+\delta_z\,d\arg z.
\end{equation}
For an admissible capped boundary class, write
\[
n_x=\frac1{2\pi}\oint d\arg x,\qquad
n_y=\frac1{2\pi}\oint d\arg y,\qquad
n_z=\frac1{2\pi}\oint d\arg z.
\]
Since
\[
w=\frac{x^3z}{y^2},
\]
the degree of the projected boundary over \(\gamma\) is
\[
3n_x-2n_y+n_z.
\]
On the balanced locus, the conic-fiber circle has zero action, while
the \(w\)- and conic-base terms contribute
\(\mathcal A_\gamma\) for each turn around \(\gamma\). Stokes'
theorem therefore gives
\begin{align}
\int_\beta\omega_0
={}&
\left(2\pi(1/2+\delta_x)+3\mathcal A_\gamma\right)n_x
\notag\\
&+
\left(2\pi(1/2+\delta_y)-2\mathcal A_\gamma\right)n_y
\notag\\
&+
\left(2\pi\delta_z+\mathcal A_\gamma\right)n_z.
\label{eqn:area-windings}
\end{align}
The product-model Maslov calculation gives
\begin{equation}\label{eqn:maslov-windings}
\mu(\beta)=2(n_x+n_y+n_z).
\end{equation}
Here the vertical conic bundle pair has Maslov index zero, and the
fixed-squared-phase capping path contributes no additional winding
at a branch switch. Substitution of \eqref{eqn:monotone-deltas} into
\eqref{eqn:area-windings} gives
\[
\int_\beta\omega_0
=
E(n_x+n_y+n_z)
=
\frac E2\,\mu(\beta),
\]
as required. In fact, this calculation identifies the Liouville
and Maslov homomorphisms on the entire group of admissible capped
boundary paths, not only on those represented by holomorphic discs.
\end{proof}

\section{Background on immersed Lagrangian Floer theory}\label{s:fukaya-immersed}
We provide a summary of immersed Lagrangian Floer theory following \cite[Section 3]{fukaya-immersed}. We do not need the full power of the virtual framework in this paper except for the Hamiltonian invariance of Floer cohomology that is built into the full package \cite{FOOO_Book}. Instead, the moduli spaces of $J$-holomorphic discs arising in our discussion satisfy Fredholm regularity and the corresponding evaluation maps are submersive for elementary reasons. We include such an exposition for completeness. Other approaches (see, e.g., \cite{charest-woodward,palmer-woodward}) should also suffice for our purpose.

\subsection{Lagrangian with clean self-intersection}
Let $(M^{2n}, \omega)$ be a symplectic manifold with bounded geometry. A Lagrangian immersion is a smooth manifold $L^n$ together with an immersion $\iota_L: L \to M$ such that the differential $d\iota_L$ is injective at every point and the condition $\iota_L^* \omega = 0$ holds. We denote the image of $L$ under $\iota_L$ by $\ov{L} \subset M$. We also use the notation $L \looparrowright M$ and omit $\iota_L$ to describe the Lagrangian immersion.

\begin{defn}
    We say a Lagrangian immersion $\iota_L: L \to M$ has clean self-intersection if the following holds.
    \begin{itemize}
        \item The fiber product $L \times_M L = \{ (p,q) \in L \times L \ | \ \iota_L(p)=\iota_L(q) \}$ is a smooth manifold.
        \item Given $(p,q) \in L \times_M L$, we have $T_{(p,q)} (L \times_M L) = \{ (v_1, v_2) \in T_p L \times T_q L \ | \ d\iota_L(v_1) = d\iota_L(v_2) \}$.
    \end{itemize}
\end{defn}

We can decompose $L \times_M L$ into a union of connected components
$$
L \times_M L = L \cup \coprod_{a \in A} L_a,
$$
where $L$ denotes the diagonal component and $\{ L_a \}_{a \in A}$ is the set of \emph{switching} components, i.e., the preimage of the double points of the immersion $L \looparrowright M$. In this paper, all the Lagrangian immersions are oriented and Spin,
by which we mean an orientation and a Spin structure on $L$.
For each $x=(p,q)$ in a switching component $L_a$, we choose smooth
paths $\lambda_x\colon [0,1]\to \mathrm{LGr}(T_{\iota_L(p)}M)$ in the oriented Lagrangian Grassmannian that depend smoothly on $x$ and satisfy
\begin{enumerate}
    \item $\lambda_x(0)=(d\iota_L)_p(T_pL)$;
    \item $\lambda_x(1)=(d\iota_L)_q(T_qL)$;
   \item For every $t\in[0,1]$, the plane $\lambda_x(t)$ contains
      the common tangent space $(d\iota_L)_p(T_pL)\cap(d\iota_L)_q(T_qL)$
      of the two branches.
\end{enumerate}
Given such paths, for any $x \in L_a$, one can define a pair of Fredholm operators $\ov{\partial}_{Z_{\pm}, \lambda_x}$ (see \cite[Section 8.1.3]{FOOO_Book}). Varying $x$ over a connected component $L_a$, the determinant lines $\det(\mathrm{Ind}(\ov{\partial}_{Z_{\pm}, \lambda_x}))$ define real line bundles $\Theta^{\pm}_a \to L_a$ such that $\Theta^-_{a} \otimes \Theta^+_a \cong \det TL_a$. See \cite[Lemma-Definition 3.10]{fukaya-immersed} for details.

\subsection{Novikov rings and Floer cochains}
We work over ${\mb R}$ when discussing Floer theory. We consider the universal Novikov ring
$$
\Lambda_0 := \big\{ \sum_{i=0}^{\infty} a_i T^{r_i} \ | \ a_i \in {\mb R}, r_i \in {\mb R}_{\geq 0}, \lim_{i \to \infty} r_i = +\infty \big\},
$$
and the universal Novikov field
$$
\Lambda := \big\{ \sum_{i=0}^{\infty} a_i T^{r_i} \ | \ a_i \in {\mb R}, r_i \in {\mb R}, \lim_{i \to \infty} r_i = +\infty \big\}.
$$
Due to Gromov compactness, we can define our operations on the Floer cochains over a subring $\Lambda_{G} \subset \Lambda_0$, where $G \subset {\mb R}_{\geq 0}$ is a discrete monoid and $\Lambda_{G}$ consists of series whose exponents lie in $G$.

Given a smooth manifold $N$ and a principal $O(1)$-bundle $\Theta \to N$, write $\Omega(N;\Theta)$ for the ${\mb R}$-vector space of differential forms on $N$ with coefficients in $\Theta$.
\begin{defn}\label{defn:floer-cochain}
    Given a Lagrangian immersion $L \looparrowright M$ from above, we define the Floer cochain group to be
    \begin{equation}\label{eqn:floer-cochain}
        CF(L;\Lambda_0) := (\Omega(L) \widehat{\otimes}_{\mb R} \Lambda_0) \oplus \bigoplus_{a \in A} (\Omega(L_a;\Theta_a^-)[\mathrm{ind}(\ov{\partial}_{Z_{-}, \lambda_x})] \widehat{\otimes}_{\mb R} \Lambda_0).
    \end{equation}
\end{defn}
We also write
$$
CF(L;{\mb R}) := \Omega(L) \oplus \bigoplus_{a \in A} \Omega(L_a;\Theta_a^-)[\mathrm{ind}(\ov{\partial}_{Z_{-}, \lambda_x})].
$$

\subsection{Moduli space of holomorphic discs}
Now we fix an $\omega$-compatible almost complex structure $J$ on $M$. Introduce the notation $A^+ := A \cup \{*\}$, where $\{*\}$ is thought of as the index for the component $L$ in $L \times_M L$. 
\begin{defn}\label{defn:moduli-disc}
    Given $\beta \in H_2(M, \ov{L};\mathbb{Z})$ and $\vec{a} = (a_0, \dots, a_k) \in (A^+)^{\times k+1}$, we consider objects $(u, \vec{z}, \gamma)$ where:
    \begin{enumerate}
        \item $u:D^2 \to M$ is $J$-holomorphic with $u(\partial D^2) \subset \ov{L}$, and $u_*([D^2, \partial D^2]) = \beta$;
        \item $\vec{z} = (z_0, z_1, \dots, z_k)$ is a cyclically ordered collection of mutually distinct marked points on $ S^1 \cong \partial D^2$, ordered counterclockwise;
        \item $\gamma: S^1 \setminus \{z_0, \dots, z_k\} \to L$ is a smooth map and $\iota_L \circ \gamma = u|_{\partial D^2 \setminus \{z_0, \dots, z_k\}}$;
        \item For $i=0, \dots, k$, we have $(\lim_{z \to z_i^-} \gamma(z), \lim_{z \to z_i^+} \gamma(z)) \in L_{a_i}$, where we use the counterclockwise orientation to determine the limits;
        \item The automorphism group of the above data, which consist of holomorphic maps $\varphi: D^2 \to D^2$ with $u \circ \varphi = u$, $\varphi(z_i) = z_i$, and $\gamma \circ \varphi|_{\partial D^2} = \gamma$, is finite.
    \end{enumerate}
    We denote by $\mathring{\mc M}_{k+1}(L;\vec{a};\beta)$ the set of such objects, with two such objects identified if they differ by an automorphism.
\end{defn}

The moduli space $\mathring{\mc M}_{k+1}(L;\vec{a};\beta)$ can be equipped with the Gromov topology, under which we have the Gromov compactification ${\mc M}_{k+1}(L;\vec{a};\beta)$, which is a compact and Hausdorff topological space. We refer the reader to \cite[Equation (3.20)]{fukaya-immersed} for a full description. It has virtual dimension
\begin{equation}\label{eqn:index}
n + \mu^{\mathrm{imm}}(\beta) + k - 2,
\end{equation}
where the Maslov index $\mu^{\mathrm{imm}}$ is computed using $\lambda_x$ following the formula \cite[Equation (33)]{Akaho_Joyce_2010}: our $\mu^{\mathrm{imm}}(\beta)$ corresponds to $\mu_{L}(\beta) - \sum_{i \in I} \eta_{\alpha(i)}$ in \emph{loc.cit.} Furthermore, this moduli space comes with continuous evaluation maps
\begin{equation}\label{eqn:evaluation}
\mathrm{ev} = (\mathrm{ev}_0, \mathrm{ev}_1, \dots, \mathrm{ev}_k):{\mc M}_{k+1}(L;\vec{a};\beta) \to L_{a_0} \times L_{a_1} \times \cdots \times L_{a_k},
\end{equation}
whose components extend the natural evaluation map on $\mathring{\mc M}_{k+1}(L;\vec{a};\beta)$ that is defined by
$$
\mathrm{ev}_i: [(u, \vec{z}, \gamma)] \mapsto (\lim_{z \to z_i^-} \gamma(z), \lim_{z \to z_i^+} \gamma(z)) \in L_{a_i}.
$$
The following summarizes \cite[Theorem 3.24, Proposition 3.29, Proposition 3.30]{fukaya-immersed}, which themselves follow \cite{FOOO_Book}.
\begin{thm}\label{thm:kuranishi}
\begin{enumerate}
    \item The moduli spaces ${\mc M}_{k+1}(L;\vec{a};\beta)$ for various $\vec{a}$ and $\beta$ can be equipped with Kuranishi structures with corners satisfying coherence conditions specified in \cite[Theorem 3.24]{fukaya-immersed}. 
    \item The evaluation map \eqref{eqn:evaluation} is the underlying continuous map of a strongly continuous map such that $\mathrm{ev}_0$ is weakly submersive.
    \item The Spin structure of $L$ canonically induces an isomorphism of principal $O(1)$-bundles $\mathfrak{o}_{{\mc M}_{k+1}(L;\vec{a};\beta)} \cong \bigotimes_{i=0}^k \mathrm{ev}_i^* \Theta^{-}_{a_i}$.
    \item There exists a system of compatible\footnote{We refer the reader to \cite[Proposition 3.30]{fukaya-immersed} for a precise description.} $CF$-perturbations $\wh{\mathfrak{G}}$ on the moduli spaces ${\mc M}_{k+1}(L;\vec{a};\beta)$ with Kuranishi structures being the outer collarings of thickenings of the Kuranishi structures in (1) for each fixed energy threshold $\omega(\beta) < E_0$ such that $\wh{\mathfrak{G}}$ is transverse to zero. Moreover, $\mathrm{ev}_0$ is strongly submersive with respect to $\wh{\mathfrak{G}}$.
\end{enumerate}
\end{thm}

Accordingly, after fixing the energy threshold $E_0$, we can define multi-linear operations on the Floer cochains (see \cite[Equation (3.32)]{fukaya-immersed})
\begin{equation}\label{eqn:correlator}
    \begin{aligned}
        \mathfrak{m}_k^{\beta}: CF(L;{\mb R})^{\otimes k} &\to CF(L;{\mb R}) \\
        (h_1, \dots, h_k) &\mapsto (-1)^{\sum_{i=1}^k i (\deg(h_i)+1)+1} (\mathrm{ev_0})_{!} (\mathrm{ev}_1^* h_1 \times \cdots \times \mathrm{ev}_k^* h_k; \wh{\mathfrak{G}})
    \end{aligned}.
\end{equation}
We assemble them to obtain $\mathfrak{m}_k^{<E_0}: CF(L;\Lambda_0)^{\otimes k} \to CF(L;\Lambda_0)$ where
$$
\mathfrak{m}_k^{<E_0} = \sum_{\omega(\beta) < E_0} T^{\omega(\beta)} \mathfrak{m}_k^{\beta}.
$$
Furthermore, we have the de Rham differential without instanton correction
$$
\mathfrak{m}_1^0(h) := d h.
$$
By \cite[Proposition 3.35]{fukaya-immersed}, $\{ \mathfrak{m}_k^{<E_0} \}$ defines a filtered curved $A_{\infty}$-structure modulo $T^{E_0}$.

Even though the above procedure only produces a curved $A_{\infty}$-structure modulo $T^{E_0}$, one can assemble the versions of different $E_0$ whose limit under further pseudo-isotopies provides a genuine curved $A_{\infty}$-structure on $CF(L;\Lambda_0)$.

\begin{thm}\label{thm:curved-existence}(\cite[Theorem 3.14]{fukaya-immersed})
    Let $L \looparrowright M$ be an oriented and Spin Lagrangian immersion with clean self-intersection as above. Then we can define a filtered curved $A_\infty$-structure $\{ \mathfrak{m}_k \}$ on $CF(L;\Lambda_0)$, which is strictly unital and $G$-gapped for a discrete monoid $G \subset {\mb R}$.
\end{thm}

Although the above construction depends on various auxiliary choices, the resulting curved $A_\infty$-algebras are homotopy equivalent.

\subsection{Floer cohomology from bounding cochain}
In this subsection, we work under the setting of Theorem \ref{thm:curved-existence}.
\begin{defn}
    Let $b \in CF^{1}(L;\Lambda_0)$ satisfy $\mathrm{val}_{T} (b) > 0$. We say $b$ is a bounding cochain or Maurer--Cartan element if 
    $$
    \sum_{k \geq 0} \mathfrak{m}_k(b, \dots, b) = 0.
    $$
\end{defn}
The set of Maurer--Cartan elements up to gauge equivalence only depends on the homotopy equivalence class of the $A_\infty$-algebra. 

If $b$ is a bounding cochain, the operator
$$
\begin{aligned}
    d_b: CF(L;\Lambda_0) &\to CF(L;\Lambda_0) \\
     h &\mapsto \sum \mathfrak{m}_k (b, \dots, b, h,b, \dots, b)
\end{aligned}
$$
is well-defined and satisfies $d_b^2 = 0$. We denote by 
$$
HF(L,b)
$$
the cohomology of the cochain complex $(CF(L;\Lambda_0) \wh{\otimes}_{\Lambda_0} \Lambda, d_b)$. By the invariance results established in the package \cite{FOOO_Book}, we have the following fact. The base change to $\Lambda$ is necessary for this statement.

\begin{prop} \label{prop:reviewnondisplace}
    If there exists $b$ such that $HF(L,b) \neq \{0\}$, then the immersed Lagrangian $L \looparrowright M$ cannot be displaced from itself by a Hamiltonian isotopy.
\end{prop}

If $b=0$ is a Maurer--Cartan element, we say $L$ is strongly unobstructed. Even though we need the complete package to conclude our result on Hamiltonian non-displeacablility, for the computation component, we have various simplifications and properties. Our actual computations in this paper are performed under ``low-tech" arguments:

\begin{prop}\label{prop:kuranishi=classical}
    Suppose that we are under the setting of Definition \ref{defn:moduli-disc} and we have $$\mathring{\mc M}_{k+1}(L;\vec{a};\beta) = {\mc M}_{k+1}(L;\vec{a};\beta).$$ Assume that every point $[(u, \vec{z}, \gamma)] \in {\mc M}_{k+1}(L;\vec{a};\beta)$ is Fredholm regular so that ${\mc M}_{k+1}(L;\vec{a};\beta)$ is a compact and smooth manifold with orientation specified by Theorem \ref{thm:kuranishi} (3). Furthermore, assume that $\mathrm{ev}_0$ is submersive. Then the correlator \eqref{eqn:correlator} can be computed by 
    \begin{equation}
        (h_1, \dots, h_k) \mapsto (-1)^{\sum_{i=1}^k i (\deg(h_i)+1)+1} (\mathrm{ev_0})_{!} (\mathrm{ev}_1^* h_1 \wedge \cdots \wedge\mathrm{ev}_k^* h_k).
    \end{equation}
\end{prop}
\begin{proof}
    By our assumptions, since the compactified moduli space is Fredholm regular, we may take the obstruction bundle data in the Kuranishi structure to be trivial. Using \cite[Page 35]{FOOO_Kuranishi}, we see that the count induced by general $CF$-perturbations reduces to the classical count from integration along the fiber.
\end{proof}

\bibliography{reference}

\bibliographystyle{amsalpha}

\end{document}